%% file: 20261218.tex
\documentclass[a4paper,reqno,12pt]{article}
\usepackage[verbose,colorlinks=true,linktocpage=true,linkcolor=blue,citecolor=blue]{hyperref}
\usepackage{amsmath,amsthm}
\usepackage{stmaryrd}
\usepackage{mathdots}
\usepackage{array}
\usepackage{multirow}
\usepackage{epic}
\usepackage{graphicx}

\usepackage{amssymb, upgreek}
\usepackage{bm}
\usepackage{mathtools}
\usepackage{latexsym,todonotes}
\usepackage{pdflscape}
\usepackage[all]{xy}
\usepackage{color}
\usepackage{multicol}
\usepackage{chngcntr} 
\usepackage[normalem]{ulem}
\usepackage[mathscr]{euscript}

\newtheorem{theorem}{Theorem}[section]
\newtheorem{lemma}[theorem]{Lemma}
\newtheorem{proposition}[theorem]{Proposition}

\newtheorem{remark}[theorem]{Remark}
\theoremstyle{definition}
\newtheorem{definition}[theorem]{Definition}
\newtheorem{example}[theorem]{Example}

\newtheorem*{mainthm1}{Theorem A}
\newtheorem*{mainthm2}{Theorem B}
\newtheorem*{mainthm3}{Theorem C}
\newtheorem*{mainthm4}{Theorem D}

\newcommand{\U}{\mathrm{U}}
\newcommand{\g}{\mathfrak{g}}
\newcommand{\osp}{\mathfrak{osp}}
\begin{document}
\title{The center and the Harish-Chandra homomorphism for $\ell$-Takiff superalgebra $\mathfrak {osp}(1|2n)_{\ell}$}
\author{Yongjie Wang ${}^{1}$ and Chuzhao Xu ${}^{2}$\footnote{Corresponding Author.}}
\maketitle

\begin{center}
\footnotesize
\begin{itemize}
\item[1] School of Mathematics, Hefei University of Technology, Hefei, Anhui, 230009, China.
\item[2] School of Mathematics, University of Science and Technology of China, Hefei, Anhui, 230026, China.
\end{itemize}
\end{center}

\begin{abstract}
Let $\g=\mathfrak{osp}(1|2n)$ and $\g_{\ell}=\g\otimes \mathbb C[t]/(t^{\ell+1})$ be its $\ell$-th Takiff superalgebra. We show that the center of the universal enveloping algebra $\U(\g_{\ell})$ is a polynomial algebra in $n(\ell+1)$ generators. A key step is to prove that restriction to the even part $\mathfrak {sp}(2n)_{\ell}$ induces an isomorphism between the algebras of the corresponding invariant polynomials. We then compute the images of these generators under the Harish-Chandra homomorphism. It turns out that the image of the center is a proper subalgebra of $S(\mathfrak h_{\ell})^W$ with the same field of fractions. As an application, we determine when two Verma modules over $\g_{\ell}$ have the same central character, provided that the top component of one of their highest weights is regular. As a byproduct, we establish the Feigin-Frenkel theorem for \(\mathfrak{osp}(1|2n)\). In particular, we show that the Segal-Sugawara vectors \(\Phi_2,\Phi_4,\ldots,\Phi_{2n}\) constructed by Molev and Nurcombe form a complete set of Segal-Sugawara vectors, thereby confirming their conjecture in the case \(M=1\).
\bigskip

\noindent\textit{MSC(2020):} 17B10, 17B35.
\bigskip

\noindent\textit{Keywords:}  Lie superalgebra; Center; Segal-Sugawara vectors; Takiff algebra; Harish-Chandra homomorphism
\end{abstract}
\tableofcontents
\maketitle
\section{Introduction}
In the representation theory of Lie algebras and Lie superalgebras, the center of the universal enveloping algebra is a natural object of study because its action can distinguish modules with different central characters. For a highest-weight module, each central element acts by a scalar, and the Harish-Chandra homomorphism expresses this scalar as a polynomial in the highest weight. For a complex semisimple Lie algebra, the Harish-Chandra isomorphism identifies the center of its universal enveloping algebra with the algebra of Weyl group invariant polynomials on the dual of a Cartan subalgebra. In particular, two highest weights determine the same central character if and only if they lie in the same orbit under the dot action of Weyl group \cite[Section 1]{Humphreys2008}. Explicit central generators also play a role in the classification of simple Whittaker supermodules. For the Takiff Lie superalgebra $\mathfrak{osp}(1|2)\otimes\mathbb C[t]/(t^2)$, the center has two polynomial generators. After fixing a Whittaker character, W. Wang and the present authors \cite{TakiffWhittaker2026} use the scalars by which these generators act to distinguish the cases in their classification of simple Whittaker supermodules.

For a finite-dimensional complex semisimple Lie algebra $\mathfrak a$ and an integer $\ell\ge 1$, let $\mathfrak a_\ell=\mathfrak a\otimes\mathbb C[t]/(t^{\ell+1})$ be its \(\ell\)-th Takiff algebra. Geoffriau \cite{geoffriau1995} described the center of $\U(\mathfrak a_{\ell})$ through its Harish-Chandra image. If $\mathfrak h_{\mathfrak a}$ is a Cartan subalgebra of $\mathfrak a$ and $W_{\mathfrak a}$ is its Weyl group, this image coincides with the restriction of $S(\mathfrak a_\ell)^{\mathfrak a_\ell}$ to $(\mathfrak h_{\mathfrak a})_\ell^*$. It is a proper subalgebra of $S((\mathfrak h_{\mathfrak a})_\ell)^{W_{\mathfrak a}}$ with the same field of fractions, where $W_{\mathfrak a}$ acts diagonally. On the invariant-theoretic side, Ra\"{\i}s and Tauvel \cite{rais1992index} constructed polynomial generators of $S(\mathfrak a_{\ell})^{\mathfrak a_{\ell}}$ by expanding the basic invariants of $\mathfrak a$ along truncated polynomial curves. Macedo and Savage \cite{macedo2019invariant} extended this construction to truncated multicurrent algebras. For the enveloping algebra itself and complex simple Lie algebra, Molev \cite{molev2021casimir} constructed explicit polynomial generators of the center using generating matrices.

For the Lie superalgebra \(\mathfrak g=\mathfrak{osp}(1|2n)\), both the center and its Harish-Chandra image are known at level zero. Let \(\mathfrak h\) be its standard Cartan subalgebra and let \(W\) be the Weyl group of its even part \(\mathfrak{sp}(2n)\). The Harish-Chandra homomorphism identifies the center $\mathcal Z(\g)$ with $S(\mathfrak h)^W$, the algebra of symmetric polynomials in the squares of the Cartan coordinates \cite{cheng2012dualities,musson1997center}. Sergeev's restriction theorem \cite{sergeev1999invariant} gives the corresponding description of the invariant polynomials, with basic degrees \(2,4,\ldots,2n\). In the natural representation, the construction of Luo and Wang \cite{luo2024schur} yields explicit central generators as supertraces of even powers of a generating matrix. 

These results leave open the corresponding problem for the Takiff Lie superalgebras $\mathfrak g_\ell=\mathfrak{osp}(1|2n)\otimes\mathbb C[t]/(t^{\ell+1})=\g_{\ell,\bar 0}\oplus \g_{\ell,\bar 1}$
at arbitrary rank \(n\) and positive level \(\ell\). The rank one, $1$-Takiff case provides an example in which the central generators are known and enter directly into a classification problem \cite{TakiffWhittaker2026}. In general, one seeks a uniform construction of generators for \(\mathcal Z(\mathfrak g_\ell)\) and an explicit description of their images under the Harish-Chandra homomorphism \cite{CW2025}. Such a description would also determine which highest weights can be distinguished by their central characters. 

As $\ell$ varies, the invariant polynomials of $\mathfrak g_\ell$ also enter the description of the critical-level center associated with the affine Lie superalgebra $\widehat{\mathfrak g}$.
For a finite-dimensional complex simple Lie algebra of rank $r$, the Feigin-Frenkel theorem states that the center of the universal affine vertex algebra at the critical level is freely generated, as a polynomial algebra, by $r$ Segal-Sugawara vectors and all their successive translates~\cite[Section~6.3]{molev2018Sugawara}.
For $\mathfrak{osp}(1|2)$, Adamovi\'c~\cite[Remark~10]{Adamovic} suggested a description of the critical-level center in terms of a single differential generator.
Molev and Nurcombe~\cite[Theorem~2.1]{molev2026Segal} constructed Segal-Sugawara vectors $\Phi_m$ for $\mathfrak{osp}(M|2n)$. 
For odd $M$, they~\cite[Conjecture~2.3]{molev2026Segal} conjectured that the vectors $\Phi_2,\Phi_4,\ldots$ generate the center as a differential superalgebra. For even \(M=2m\), Liu, Molev and Zhang~\cite{Liu2026} used the super Pfaffian to construct a central element of \(\U(\mathfrak{osp}(2m|2n))\) and a corresponding Segal-Sugawara vector \(S\). 

In this paper, we extend this explicit description of the center and the results of \cite{geoffriau1995} to the Takiff Lie superalgebra \(\g_{\ell}=\mathfrak{osp}(1|2n)_\ell\). We construct explicit generators of \(\mathcal Z(\mathfrak g_\ell)\) and prove that the assignment sending each generator to its PBW top degree component extends to a filtered algebra isomorphism \(\mathcal Z(\mathfrak g_\ell)\rightarrow S(\mathfrak g_\ell)^{\mathfrak g_\ell}\), which coincides with the reverse of the Duflo isomorphism for $\g_{\ell}$. We also generalize Geoffriau’s Harish-Chandra isomorphism theorem to \(\mathfrak g_\ell\). More precisely, the Harish-Chandra homomorphism identifies $\mathcal Z(\g_{\ell})$ with the image of \(S(\mathfrak g_\ell)^{\mathfrak g_\ell}\) under restriction to \(\mathfrak h_\ell^*\). This image is a proper subalgebra of \(S(\mathfrak h_\ell)^W\), but the two algebras have the same field of fractions. As an application, we show that, whenever the top component of \(\lambda\) is regular (which
means that its stabilizer in $W$ is trivial.), \(\lambda\) and \(\mu\) have the same central character if and only if they lie in the same orbit under the shifted diagonal action of \(W\). By identifying $\g_{\ell}$ with a space of negative modes, we relate these symbols to successive translates of the basic invariants of $\g$. This correspondence allows us to prove that $\Phi_2,\Phi_4,\dots ,\Phi_{2n}$ form a complete set of Segal-Sugawara vectors.

The paper is organized as follows. In Section \ref{sec:ori}, we fix a matrix realization of \(\mathfrak g\) and the invariant bilinear form used to define the generating matrix \(X\). We recall the Harish-Chandra homomorphism and the Chevalley restriction theorems for $\g$, and show that the elements $\operatorname{str}(X^{2k})$, $1\le k\le n$, are algebraically independent and freely generate $\mathcal{Z}(\g)$.

In Section \ref{sec:gl}, we extend this construction to $\g_{\ell}$. Let $X^{(s)}$ be the matrix obtained from $X$ by replacing each entry $x$ with $x\otimes t^s$. For an even formal variable $u$, set
$$
X(u)=\sum_{s=0}^{\ell}X^{(s)}u^s,\qquad \operatorname{str}\left(X(u)^m\right)=\sum_{r=0}^{m\ell}C_m^{(r)}u^r.
$$
We first prove that $C_{2k}^{(2k\ell-i)}$ is central whenever $0\le i\le \ell$. To show that coefficients corresponding to $1\le k\le n$ freely generate the center, we study their PBW top degree components $P_{k,i}$. By analyzing restriction to the even part $\g_{\ell,\bar 0}$, we obtain the following description of the invariant algebra.
\begin{mainthm1}[Theorem~\ref{theo:Yglge}]
    Let $\g=\mathfrak{osp}(1|2n)$ and integer $\ell\ge 1$. The restriction homomorphism $\operatorname{Res}:S(\g_{\ell})\rightarrow S(\mathfrak g_{\ell,\bar 0})$ induces an algebra isomorphism
    $$
    \operatorname{Res}:S(\g_{\ell})^{\g_{\ell}}\longrightarrow S(\mathfrak g_{\ell,\bar 0})^{\mathfrak g_{\ell,\bar 0}}.
    $$
    Moreover, $S(\g_{\ell})^{\g_{\ell}}$ is the polynomial algebra freely generated by
    \begin{equation*}
        P_{k,i},\qquad 1\le k\le n,\quad 0\le i\le \ell.
    \end{equation*}
\end{mainthm1}

Combining Theorem A with a PBW filtration argument yields our description of the center.
\begin{mainthm2}[Theorem~\ref{main}]
    The center $\mathcal Z(\g_{\ell})$ is the polynomial algebra freely generated by the $n(\ell+1)$ elements 
    $$
    C_{2k}^{(2k\ell-i)},\qquad  1\le k\le n,\quad 0\le i\le \ell .
    $$
    Consequently, the assignment $C_{2k}^{(2k\ell-i)}\mapsto P_{k,i}$ for $1\le k\le n$ and $0\le i\le \ell$, extends uniquely to a filtered algebra isomorphism
    $$
    \Phi:\mathcal Z(\g_{\ell})\longrightarrow S(\g_{\ell})^{\g_{\ell}}.
    $$
\end{mainthm2}
It is worth remarking that the filtered algebra homomorphism coincides with the inverse of the Duflo isomorphism \cite{ADS}.

In Section \ref{sec:HC}, we study the Harish-Chandra homomorphism $\psi_{\ell}$. We construct explicit polynomials $Q_{k,i}\in S(\mathfrak h_{\ell})$ and prove that
$$
\psi_{\ell}\left(C_{2k}^{(2k\ell-i)}\right)=Q_{k,i},\qquad 1\le k\le n,\quad 0\le i\le \ell.
$$
It follows that $\psi_{\ell}$ identifies the center with the polynomial algebra
$$
\mathcal Q_{\ell}=\mathbb C[Q_{k,i}|1\le k\le n,0\le i\le \ell].
$$
We identify \(\mathcal Q_\ell\) with the image of \(S(\mathfrak g_\ell)^{\g_{\ell}}\) under restriction to $\mathfrak h_{\ell}$, and show that it is a proper subalgebra of $S(\mathfrak h_{\ell})^W$. Nevertheless, these two algebras have the same field of fractions, which gives the following result.
\begin{mainthm3}[Theorem~\ref{theo:fraciso}]
    The Harish-Chandra homomorphism $\psi_{\ell}$ extends uniquely to a field isomorphism
    $$
    \operatorname{Frac}(\mathcal Z(\g_{\ell}))\longrightarrow \operatorname{Frac}\left(S(\mathfrak h_{\ell})^{W}\right),\quad \ell\geq1.
    $$
\end{mainthm3}
For $\ell=0$, the classical Harish-Chandra isomorphism identifies $\mathcal Z(\g)$ with $S(\mathfrak h)^W$. However, this is no longer the case when $\ell\geq 1$, since the Harish-Chandra homomorphism $\psi_\ell$ is not surjective. Indeed, although $S(\mathfrak h)^W$ is naturally embedded in $S(\mathfrak h_\ell)^W$, none of its nonconstant generators belongs to the image of $\psi_\ell$. Consequently, the image of $\psi_\ell$ is a proper subalgebra of $S(\mathfrak h_\ell)^W$, even though the two algebras have the same field of fractions. This phenomenon is consistent with the corresponding result of Geoffriau \cite{geoffriau1995} for Takiff Lie algebras.

In Section~\ref{sec:ffosp}, as an application of Theorem~\ref{theo:Yglge}, we establish the Feigin-Frenkel theorem for \(\mathfrak{osp}(1|2n)\), which states that the center of vertex algebra $V_{-h^{\vee{}}}(\mathfrak{g})$ at critical level is a polynomial algebra. In particular, we show that the Segal-Sugawara vectors \(\Phi_2,\Phi_4,\ldots,\Phi_{2n}\), constructed by Molev and Nurcombe in \cite{molev2026Segal}, form a complete set of Segal-Sugawara vectors, also remarked by Adamovi\'{c} in \cite[Remark 10]{Adamovic}, thereby proving their conjecture \cite[Conjecture 2.3]{molev2026Segal} in the case \(M=1\).
\begin{mainthm4}[Feigin-Frenkel Theorem~\ref{thm:FFosp}]
The vectors $\Phi_2,\Phi_4,\ldots,\Phi_{2n}$ form a complete set
of Segal--Sugawara vectors for $\g$. More precisely,
\[
 \mathfrak z(\widehat\g)=
 \mathbb C\left[\tau^i\Phi_{2k}\mid 1\le k\le n,\ i\ge0\right],
\]
and are all algebraically independent generators.
\end{mainthm4}
\noindent{\bf Notations and terminologies:}

Throughout this paper, we will use the standard notation $\mathbb{Z}$ that represents the sets of integers. Denote by $\mathcal{Z}(\g)$ the center of the universal enveloping (super)algebra of a Lie superalgebra $\mathfrak{g}$. The Kronecker delta $\delta_{ij}$ is equal to $1$ if $i=j$ and $0$ otherwise.

We write $\mathbb{Z}_2=\left\{\bar{0},\bar{1}\right\}$. For a homogeneous element $x$ of an associative or Lie superalgebra, we use $|x|$ to denote the parity of $x$ with respect to the $\mathbb{Z}_2$-grading. Throughout the paper, when we write $|x|$ for an element $x$,  we will always assume that $x$ is a homogeneous element and automatically extend the relevant formulas by linearity (whenever applicable). The tensor product of two superalgebras $A$ and $B$ carries a superalgebra structure by 
$$(a_1 \otimes b_1)\cdot(a_2\otimes b_2) =(-1)^{|a_2||b_1|}a_1a_2\otimes b_1b_2,$$
for homogeneous elements $a_i\in A, b_i\in B$ with $i=1,2$.

Let $\mathbb{C}^{N}$ be an $N$-dimensional vector superspace with homogeneous basis $e_1,e_2,\cdots,e_N$. We briefly denote the parity of $e_k$ with $|k|$ for all $k$. Let $\mathrm{End}(\mathbb{C}^N)$ be the endomorphism algebra of superspace $\mathbb{C}^{N}$. 

We will need tensor product superalgebras of the form 
$\mathcal A\otimes \mathrm{End}(\mathbb{C}^N)^{\otimes m}$. For any $1\leq a\leq m$ and $X=\sum\limits_{i,j=1}^NX_{ij}\otimes e_{ij}\in\mathcal A\otimes \mathrm{End}(\mathbb{C}^N)$, we will denote by $X_a$ the element associated with the $a$th copy of $\mathrm {End}(\mathbb{C}^N)$ so that 
$$
X_a=\sum\limits_{i,j=1}^NX_{ij}\otimes  1^{\otimes (a-1)}\otimes  e_{ij}\otimes 1^{\otimes (m-a)}\in\mathcal A\otimes \mathrm{End}(\mathbb{C}^N)^{\otimes m}.
$$ 
The supertrace map $\operatorname{str}\colon\mathrm{End}(\mathbb{C}^N)\rightarrow\mathbb{C}$ is defined by $e_{ij}\mapsto (-1)^{|i|}\delta_{ij}.$ 
Furthermore, for any $a\in\{1,\ldots,m\}$ the partial supertrace $\operatorname{str}_{a}$ will be defined as follows:
$$\operatorname{str}_{a}:\ \mathrm{End}(\mathbb{C}^N)^{\otimes m}\longrightarrow\mathrm{End}(\mathbb{C}^N)^{\otimes (m-1)},$$
which takes the supertrace on the $a$-th copy of $\mathrm{End}(\mathbb{C}^N)$ and acts the identity map on all the remaining copies.

The transpose and supertranspose maps $\operatorname{t,st}\colon \mathrm{End}(\mathbb{C}^N)\rightarrow \mathrm{End}(\mathbb{C}^N)$ are defined by $e_{ij}\mapsto e_{ji}$ and $e_{ij}\mapsto (-1)^{|j|(|i|+|j|)}e_{ji}$, respectively.

\medskip
{\bf  Acknowledgment}.  The first author is supported by NSF of China (Grants No. 12471025), and Anhui Provincial Natural Science Foundation 2308085MA01, and the Fundamental Research Funds for the Central Universities JZ2025HGTG0251.
The paper was partially written up during the first author visit to NCTS in Taipei in December 2025, from which we gratefully acknowledge the support and excellent working environment.
The authors would like to thank Chih-Whi Chen and Shun-Jen Cheng for their kind invitations, helpful discussions, and valuable comments. The authors are grateful to Alexander Molev for pointing out the application of our invariant-theoretic result to the Feigin–Frenkel center of \(\mathfrak{osp}(1|2n)\) and for suggesting the approach to the proof, which resulted in the addition of Section~\ref{sec:ffosp}.

\section{Preliminaries and the center of $\U \mathfrak (\g)$}\label{sec:ori}
Throughout this paper, let $\g=\osp(1|2n)$ and let $V=V_{\bar 0}\oplus V_{\bar 1}$ be its natural module, with $\operatorname{dim}V_{\bar 0}=1$ and $\operatorname{dim}V_{\bar 1}=2n$. In this section, we construct the matrix $X$, following the matrix approach of \cite{molev2021casimir}, which will be used for the Takiff extension and review the result that the Gelfand invariants $\operatorname{str}(X^{2k})$, $1\le k\le n$, freely generate $\mathcal Z(\g)$.

\subsection{Matrix realization and the invariant bilinear form}
Suppose $B(\cdot,\cdot)$ is a non-degenerate supersymmetric even bilinear form on $V$. This means that the restriction of $B$ to $V_{\bar{0}}$ is symmetric, the restriction of $B$ to $V_{\bar{1}}$ is skew-symmetric, and $V_{\bar{0}}$ and $V_{\bar{1}}$ are orthogonal with respect to $B$. The ortho-symplectic Lie superalgebra $\mathfrak{osp}(1|2n)$, simply denote by $\mathfrak{g}$, is the Lie sub-superalgebra of $\mathrm{End}(V)$ that preserves the form $B$. More precisely, 
$\mathfrak{g}=\mathfrak{g}_{\bar{0}}\oplus \mathfrak{g}_{\bar{1}}, \text{ where }$
$$
\mathfrak{g}_s=\left\{a\in \mathrm{End}(V)_s\left| B(ax,y)=-(-1)^{s\cdot|x|}B(x,ay)\right.~~\forall x,y\in V\right\},
$$
with $s\in\mathbb{Z}_2.$
Choose a homogeneous basis $\{e_i\}_{1\leq i\leq N}$, where $N=2n+1$, such that $e_{n+1}$ is even and all other basis vectors are odd, then the Gram matrix $T$ of form $B$ can be written as 
\[
T = \begin{pmatrix}
    & & -J_n \\
    & 1 & \\
    J_n & &
\end{pmatrix}_{N\times N},\quad \text{where}\quad
J_n=\begin{pmatrix}
& & 1 \\
& \iddots & \\
1 & &
\end{pmatrix}_{n\times n}.
\]
 Set $i'=N+1-i$ and 
$$
\epsilon_i = 
\begin{cases}
1, & 1 \le i \le n+1,\\
-1, & n+2 \le i \le N,
\end{cases} \quad\text{and}\quad |i|=
\begin{cases}
0, & i=n+1,\\
1, & i\neq n+1.
\end{cases}
$$
An element $A=\mathop{\sum}\limits_{i,j=1}^{N} a_{ij}e_{ij}\in \mathrm{End}(V)$ with respect to this basis $\{e_i\}_{1\leqslant i\leqslant N}$, where $e_{ij}e_k=\delta_{jk}e_i$,  belongs to $\mathfrak{g}$ if and only if it satisfies $TA=-A^{\mathrm{st}}T$, i.e.,
\begin{equation*}
a_{ij}=-(-1)^{|i|(|i|+|j|)}\epsilon_{i}\epsilon_{j}a_{j'i'},\quad i,j=1,2,\cdots,N.
\end{equation*}
The ortho-symplectic Lie superalgebra $\mathfrak{g}$ is spanned by $$F_{ij}=e_{ij}-(-1)^{|i|(|i|+|j|)}\epsilon_{i}\epsilon_{j}e_{j'i'},\quad |F_{ij}|=|i|+|j|.$$

Since $|i|=|i'|$ and $\epsilon_{i'}=(-1)^{|i|}\epsilon_i$, we obtain
\begin{equation}\label{eq:Feq}    
F_{j'i'}=-(-1)^{|i||j|+|i|}\epsilon_i \epsilon_j F_{ij}.
\end{equation} 
We construct the index set $I$ by choosing one representative from each pair $\{(i,j),(j',i')\}$ such that $F_{ij}\ne 0$. By \eqref{eq:Feq}, the elements $\left\{F_{ij} \mid (i,j) \in I \right\}$ form a homogeneous basis of $\g$.

The natural representation defines an invariant bilinear form on $\g$ by
\begin{equation}\label{eq:str}
    \langle x,y\rangle= \operatorname{str}(xy),\qquad x,y\in \g.
\end{equation}
It is nondegenerate, even, supersymmetric and invariant. 
This identifies $\mathfrak g$ with $\mathfrak g^*$. We also use the nondegenerate invariant bilinear form to identify \(\mathfrak h\) with \(\mathfrak h^*\). Let $F^{ij}$ be the basis of $\mathfrak g$ dual to $F_{ij}$ with respect to this form, that is, $\left\langle F_{ij},F^{kl}\right\rangle=\delta_{ik}\delta_{jl}$. We then define the Casimir element
\begin{equation}\label{eq:tensor}
\overline{\Omega} = \sum_{(i,j)\in I} (-1)^{|i|+|j|} F_{ij} \otimes F^{ij} .
\end{equation}

Let $\rho: \mathfrak{g} \rightarrow \mathfrak{gl}(V)$ be the natural representation. For each basis element $F_{ij}$, the entries of $\rho(F_{ij})$ are given by
$$
(\rho(F_{ij}))_{kl} =\delta_{ik}\delta_{jl}-(-1)^{|i||j|+|i|}\epsilon_i \epsilon_j\delta_{j'k}\delta_{i'l}.
$$
We define
\begin{equation}\label{eq:Xpre}
    \Omega = 2(\rho \otimes \rho)\left(\overline{\Omega}\right),\quad   X=-2(\operatorname{id}\otimes \rho )\left(\overline \Omega \right)=\sum_{i,j=1}^N x_{ij} \otimes e_{ij}.
\end{equation}
\begin{proposition}\label{Fij}
    The matrix $X$ is independent of the choice of $I$ and satisfies $x_{ji} = (-1)^{|j|+1} F_{ij}$.
\end{proposition}
\begin{proof}
    Since $|i|=|i'|$ and $\epsilon_{i'}=(-1)^{|i|}\epsilon_{i}$, equation \eqref{eq:str} gives 
    \begin{equation}\label{eq:FF}
            \langle F_{ij},F_{kl}\rangle=2(-1)^{|i|}\delta_{jk}\delta_{il}-2(-1)^{|i||j|+|i|+|j|}\epsilon_i\epsilon_j\delta_{i'k}\delta_{j'l}.
    \end{equation}
    
    Equation \eqref{eq:FF} shows that a nonzero pairing can occur only when $(k,l)=(j,i)$ or $(k,l)=(i',j')$. We have
    \begin{equation}\label{eq:F^ij}
        F^{ij} =
        \begin{cases}
            \frac{1}{2}(-1)^{|i|}F_{ji}, & i'\neq j,\\[4pt]
            \frac{1}{4}(-1)^{|i|}F_{ji}, & i'=j \text{ and } i\neq n+1.
        \end{cases}
    \end{equation}
    
    Substituting the dual-basis expressions in \eqref{eq:F^ij} into \eqref{eq:Xpre} and combining the definition of $I$, we have
    $$
    X=-2(\operatorname{id}\otimes \rho)\left(\overline{\Omega}\right)=\sum_{i,j=1}^N(-1)^{|j|+1}F_{ij}\otimes e_{ji}.
    $$
    
 Comparing the coefficients of $e_{ji}$ gives the stated formula for $x_{ji}$. Since the sum runs over all $i,j$, the expression for $X$ is independent of \(I\).
\end{proof}
\subsection{Harish-Chandra homomorphism and invariant polynomials}
Fix a triangular decomposition
$\mathfrak g=\mathfrak n^-\oplus\mathfrak h\oplus\mathfrak n^+.$
The root system of $\mathfrak g$ is 
\[
\Delta=\{\pm\varepsilon_i\pm\varepsilon_j,\,\pm\varepsilon_k,\,\pm2\varepsilon_k|1\leq i<j\leq n,\;1\leq k\leq n\},
\]
with even and odd parts 
$$
    \Delta_{\bar 0}=\{\pm\varepsilon_i\pm\varepsilon_j,\,\pm2\varepsilon_k|1\leq i<j\leq n,\;1\leq k\leq n\},\quad \Delta_{\bar 1}=\{\pm\varepsilon_k|1\leq k\leq n\}.
$$
By the PBW theorem, there is a vector space decomposition 
$$\U(\mathfrak g)=\U(\mathfrak h)\oplus\left(\mathfrak n^-\U(\mathfrak g)+\U(\mathfrak g)\mathfrak n^+\right).$$ Let 
$$\pi_0:\U(\mathfrak g)\longrightarrow \U(\mathfrak h)\cong  S(\mathfrak h)$$
be the projection associated with this decomposition. The 
Harish-Chandra homomorphism is defined as follows.
$$
\psi:\mathcal{Z}(\mathfrak g)\longrightarrow S(\mathfrak h),\quad \psi(z)(\mu)=\pi_0(z)(\mu-\varrho),
$$

where $\varrho=\frac{1}{2} (\sum_{\alpha\in\Delta_{\bar 0}^{+}}\alpha-\sum_{\beta\in\Delta_{\bar 1}^{+}}\beta)$.

\begin{proposition}[{\cite[Section 2]{cheng2012dualities}}, {\cite[Section 1]{musson1997center}}]\label{prop:HC}

If $M(\lambda)$ is a highest-weight module with highest-weight vector
$v_\lambda$, then, for every $z\in \mathcal{Z}(\mathfrak g)$, we have 
$
zv_\lambda
=
\psi(z)(\lambda+\varrho)v_\lambda.
$
\end{proposition}
\begin{proposition}[Harish-Chandra homomorphism]\label{prop:HCiso}
Let $W$ be the Weyl group of $\g_{\bar 0}$. The Harish-Chandra homomorphism $\psi$ induces an algebra isomorphism 
\[
\psi :\mathcal{Z}(\g)\longrightarrow S(\mathfrak h)^{W}\cong \mathbb C\left[\varepsilon_1^2,\cdots,\varepsilon_n^2\right]^{\mathfrak{S}_n}=\mathbb C[\mathfrak{e}_1,\cdots,\mathfrak{e}_n],
\]
where $\mathfrak{e}_j=\mathfrak{e}_j\left(\varepsilon_1^2,\ldots,\varepsilon_n^2\right)$ and $\mathfrak{e}_j$ denotes the $j$-th elementary symmetric polynomial.
\end{proposition}
\begin{proof}
    See \cite[Section 2]{cheng2012dualities}, \cite[Section 1]{musson1997center}, \cite[Section 0]{sergeev1999invariant} for more details.
\end{proof}

\subsection{Gelfand invariants for the center of $\U(\g)$}\label{subsec:sup}
In \cite{luo2024schur}, Luo and the first author of the article  established a unified construction of the Gelfand invariants via Schur-Weyl duality for classical Lie superalgebras. In this subsection, we review some fundamental results for the center of the universal enveloping superalgebra of Lie superalgebra $\g$. And then we generalize these to the Takiff Lie superalgebra $\g_{\ell}$ in Section \ref{sec:gl}. 
For Takiff setting, we recall them here in terms of matrix $X$, beginning with its commutation relation.

\begin{proposition}\label{prop:XOcommu}
For the matrix $X$ and $\Omega$, we have the identity
\[
[X_1, X_2] = \Omega X_2 - X_2 \Omega.
\]
\end{proposition}
\begin{proof}
Similar to the calculation of \cite[Equation (3.21)]{luo2024schur}, we have
\[
[X_1, X_2] = (P-Q)X_2 - X_2(P-Q),
\]
where
\[
P = \sum_{i,j} (-1)^{|j|} e_{ij} \otimes e_{ji}, \qquad
Q = \sum_{i,j} (-1)^{|i||j|} \epsilon_i \epsilon_j e_{ij} \otimes e_{i'j'}.
\]
Moreover, $\Omega  = P - Q$. Hence
\[
[X_1, X_2] = \Omega X_2 - X_2 \Omega.
\]
\end{proof}
We now use the preceding matrix identity to construct the central elements of $\U(\g)$. By a similar proof of \cite[Theorem 3.16]{luo2024schur}, we obtain the following theorem.
\begin{proposition}\label{prop:inz}
For every integer $m\geq 0$, the element $\operatorname{str}(X^m)$ belongs to the center $\mathcal{Z}(\mathfrak{g})$.
\end{proposition}


The following result is well known to experts. We provide a proof for the convenience of the readers.
\begin{theorem}\label{lie}
$\left\{ \operatorname{str}(X^{2m}) \mid m = 1, 2, \dots, n \right\}$ forms a set of algebraically independent generators of $\mathcal{Z}(\mathfrak{g})$.
\end{theorem}
\begin{proof}
Set $C_k = \operatorname{str}\left(X^{k}\right)$ and $f_k=\psi(C_{2k})$ for $1\le k\le n$. By Proposition \ref{prop:HCiso}, it suffices to show that $f_1,\dots ,f_n$ freely generate $S(\mathfrak h)^W$. Indeed, $S(\mathfrak h)^W$ has transcendence degree $n$ over $\mathbb C$, so any $n$ elements that generate it as a $\mathbb C$-algebra are algebraically independent.

Let $\operatorname{Res}_{\mathfrak h}:S(\g)\rightarrow S(\mathfrak h)$ be the projection associated with the triangular decomposition. The PBW decomposition gives $\operatorname{gr}\pi_0=\operatorname{Res}_{\mathfrak h}$, and the translation by $\varrho $ preserves the top degree component. Thus, by Proposition \ref{Fij}, the $2k$-degree component of $f_k$ is 
\begin{equation}\label{eq:resC}
[f_k]_{2k}=\operatorname{Res}_{\mathfrak h}\left(\sigma_{2k}(C_{2k})\right)=\operatorname{str}\left((X|_{\mathfrak h})^{2k}\right)=-2\sum_{i=1}^nF_{ii}^{2k}.
\end{equation}
Here, $[f_k]_{d}$ denotes the $d$-degree component of $f_{k}$. 

Let $s_k=\sum\limits_{i=1}^nF_{ii}^{2k}$. By \cite[Proposition 1.1.2]{Sturmfels2008}, $$S(\mathfrak h)^W\cong \mathbb C[\mathfrak e_1,\dots ,\mathfrak e_n]\cong \mathbb C[s_1,\ldots,s_n],$$ with $\deg s_k=2k$. By \eqref{eq:resC}, $f_k+2s_k$ is $W$-invariant with degree less than $2k$. Hence
$$
f_1+2s_1\in \mathbb C,\qquad f_k+2s_k\in \mathbb C[s_1,\dots ,s_{k-1}],\qquad 2\le k\le n.
$$
These relations give a triangular change of generators with diagonal coefficients $-2$, which can be successively inverted for $s_1,\dots,s_n$. Thus, $S(\mathfrak h)^W\cong \mathbb C[f_1,\ldots,f_n]$ and 
$$
\mathcal{Z}(\mathfrak g)=\psi^{-1}\left(S(\mathfrak h)^W\right)\cong \psi^{-1}\left(\mathbb C[f_1,\ldots,f_n]\right)=\mathbb C[C_2,C_4,\ldots,C_{2n}].
$$
\end{proof}

\section{The center of $\U(\mathfrak {g}_{\ell})$ and the Duflo isomorphism}\label{sec:gl}
From now on, we assume $\ell\geq 1$. In this section, we investigate the center of the enveloping superalgebra of the $\ell$-Takiff superalgebra $\g_{\ell}$.

\subsection{Generating matrices and central coefficients}
Denote by $\mathcal Z(\g_{\ell})=\mathcal Z(\g_{\ell})_{\bar 0}\oplus \mathcal Z(\g_{\ell})_{\bar 1}$ the center of the enveloping superalgebra $\U(\g_{\ell})$, where
$$
\mathcal Z(\g_{\ell})_{i}=\{z\in \U(\g_{\ell})_{i}| za =(-1)^{ik}az,\quad \forall a\in \g_{\ell,k},\, k\in \mathbb Z_2\},\quad  i\in \mathbb Z_{2}.
$$
By the same argument with Lie superalgebra \cite[Section 2.2.2]{cheng2012dualities}, we have $\mathcal Z(\g_{\ell})=\mathcal Z(\g_{\ell})_{\bar 0}$.

Denote by $x^{(r)}=x\otimes t^r$ for any $x\in\g$. Introduce the polynomial generating matrix 
$$
X(u) = X^{(0)} + X^{(1)}u + \cdots +X^{(\ell)}u^{\ell},\qquad X^{(r)} = \sum_{i,j=1}^Nx_{ij}^{(r)}\otimes e_{ij}.
$$
Define the coefficients $C_{m}^{(r)}$ by
\begin{equation}\label{eq:Cmr}
    \operatorname{str}\left(X(u)^m\right) = \sum_r C_m^{(r)} u^r.
\end{equation}
\begin{proposition}\label{prop:incenter}
For every $m\ge 1$ and $m\ell-\ell\le r\le m\ell$, the coefficient $C_m^{(r)}$ belongs to $\mathcal Z(\mathfrak g_{\ell})$.
\end{proposition}

\begin{proof}
Since $\mathfrak g = [\mathfrak g, \mathfrak g]$ and $\left[\g\otimes t,\g\otimes t^{r-1}\right]=\g\otimes t^r$ for $2\leq r\leq \ell$, the Lie superalgebra $\mathfrak g_{\ell}$ is generated by elements $x_{ij}^{(0)}$ and $x_{ij}^{(1)}$, $1 \leq i, j \leq N$. Therefore, it suffices to verify that all commutators
\[
\left[x_{ij}^{(0)}, \operatorname{str} \left(X(u)^m\right)\right] \quad \text{and} \quad \left[x_{ij}^{(1)}, \operatorname{str} \left(X(u)^m\right)\right]
\]
are polynomials in $u$ of degree less than $m\ell-\ell$.

We consider the algebra $\mathrm U(\mathfrak g_{\ell}) \otimes \mathrm {End}\, \mathbb C^N \otimes \mathrm{End}\,\mathbb C^N$. The matrix commutator relation from Proposition \ref{prop:XOcommu}, applied coefficientwise to $X(u)$, gives
\begin{align*}
    \left[X_1^{(0)}, X_2(u)^m\right] =& \sum_{i=1}^m X_2(u)^{i-1} \left[X_1^{(0)}, X_2(u)\right] X_2(u)^{m-i} \\
    =& \sum_{i=1}^m X_2(u)^{i-1} \left[\Omega_{12}, X_2(u)\right] X_2(u)^{m-i}\\
    =&\left[\Omega_{12}, X_2(u)^m\right].
\end{align*}
Taking the partial supertrace gives 
\begin{equation}\label{eq:commu0}
    \left[X_1^{(0)}, \operatorname{str}_2\left( X_2(u)^m\right)\right] = 0.
\end{equation}

In addition, we have $u\left[X_1^{(1)}, X_2(u)\right] = \left[\Omega_{12}, X_2(u) - X_2^{(0)}\right]$. A similar calculation then gives
\begin{equation}\label{eq:commu1}
u\left[X_1^{(1)}, \operatorname{str}_2\left( X_2(u)^m\right)\right] = -\sum_{i=1}^m \operatorname{str}_2 \left( X_2(u)^{i-1} \left[\Omega_{12}, X_2^{(0)}\right] X_2(u)^{m-i} \right).
\end{equation}

Each summand on the right-hand side contains \(m-1\) factors of \(X_2(u)\) and one factor independent of \(u\). Its degree in \(u\) is therefore at most \((m-1)\ell\). Since the left-hand side is divisible by \(u\), we obtain
\[
\deg_u \left[X_1^{(1)},
\operatorname{str}_2\left(X_2(u)^m\right)\right]
\leq(m-1)\ell-1.
\]
Together with \eqref{eq:commu0}, this proves that the coefficients of \(u^r\), with \(m\ell-\ell\leq r\leq m\ell\), are central.
\end{proof}
\subsection{PBW filtration and coefficient polynomials}
Let $\{F_{d}\U(\g_{\ell})\}_{d\ge 0}$ be the standard PBW filtration on $\mathrm U(\g_{\ell})$, where $F_d\mathrm U(\g_{\ell})=\operatorname{span}\{x_1x_2\cdots x_s|x_j\in \mathfrak g_\ell,0\le s\leq d\}$ and $F_{-1}\U(\g_{\ell})=0$.

By \cite[Theorem 6.3.3]{musson2012lie}, we identify $\operatorname{gr}\U(\g_{\ell})$ with the supersymmetric algebra $S(\g_{\ell})$. Denote the $d$-degree component map by
$$
\sigma_d:F_d\U(\g_{\ell})\longrightarrow F_d\U(\g_{\ell})/F_{d-1}\U(\g_{\ell}).
$$ 
For a nonzero element \(a\in \U(\g_{\ell})\) of PBW degree \(d\), its top degree component is defined by $\sigma(a)=\sigma_d(a)$.

The invariant bilinear form \eqref{eq:str} extends to $\g_{\ell}$ by
\begin{equation}\label{eq:strex}
    B_\ell\left(x\otimes t^i,y\otimes t^j\right)=\delta_{i+j,\ell}\langle x,y\rangle.
\end{equation}
It is nondegenerate, even, supersymmetric and invariant. We henceforth identify $\g_{\ell}$ with $\g_\ell^*$ via $B_{\ell}$, and $\mathfrak h_{\ell}$ with $\mathfrak h_{\ell}^*$ via the restriction of $B_{\ell}$ to $\mathfrak h_{\ell}\times \mathfrak h_{\ell}$. 

The next two lemmas describe the coefficient polynomials associated with a polynomial on
$\g^*$. The first gives an explicit expansion, while the second transfers algebraic independence from a collection of polynomials on $\mathfrak g_{\bar 0}^*$ to their Takiff coefficients.
\begin{lemma}\label{stru}
Let $u$ be an even formal variable. For $0\le r\le \ell$, define $$\widetilde{f}_r:\g\longrightarrow S(\g_{\ell}),\qquad \widetilde{f}_r(x)=x\otimes t^r.$$ Set $F=\left(\widetilde{f}_0,\ldots,\widetilde{f}_\ell\right)$ and $F(u)=\sum\limits_{s=0}^{\ell}u^s\widetilde{f}_{\ell-s}$. Then, the substitution $x\mapsto F(u)(x)$ induces a homomorphism of superalgebras 
$$
S(\g)\longrightarrow S(\g_{\ell})[u], \qquad p\mapsto p(F(u)).
$$
Moreover, for each $p \in S(\mathfrak g)$, denote by \(P_i(F)\) the coefficient of \(u^i\) in \(p(F(u))\), expressed in the coordinates \(F\). Then we have
\[
p(F(u)) = \sum_{i \geq 0} u^i P_i(F),\qquad P_i\in S(\g_{\ell}).
\]
In particular,
\[
P_i(F) = \frac{1}{i!} \left. \frac{d^i}{du^i} \right|_{u=0} p(F(u)).
\]
\end{lemma}
\begin{proof}
Since the substitution is linear and preserves parity, the universal property of $S(\mathfrak g)$ gives the stated homomorphism. Let $p = x_1 x_2 \cdots x_d$, where $x_1,\dots ,x_d\in \g$ are homogeneous. Then
\[
p(F(u)) = \prod_{j=1}^d F(u)(x_j) = \prod_{j=1}^d \left( \sum_{s=0}^\ell u^s \widetilde{f}_{\ell-s}(x_j)\right)= \sum_{i \geq 0} u^i P_i\left(\widetilde{f}_0, \dots, \widetilde{f}_\ell\right).
\]
The identity follows for arbitrary $p$ by linearity.

Taylor expansion at $u=0$ gives the derivative formula
\[
p(F(u)) = \sum_{i \geq 0} \frac{u^i}{i!} \left. \frac{d^i}{du^i} \right|_{u=0} p(F(u)).
\]

This completes the proof.
\end{proof}
\begin{lemma}[{\cite[Lemma 3.3]{rais1992index}}]\label{indep}
Let $r \in \mathbb Z$ satisfy $1 \leq r \leq \dim \mathfrak g_{\bar 0}$, and let $p_1, \dots, p_r$ be polynomial functions on $\mathfrak g_{\bar 0}^*$. For any integers $i, j$ with $1 \leq i\leq r$ and $0 \leq j \leq \ell$, define
\[
P_{ij}(F) = \frac{1}{j!} \left. \frac{d^j}{du^j} \right|_{u=0} p_i(F(u)).
\]
The polynomials $P_{ij}$, $1 \leq i \leq r,0 \leq j \leq \ell$, are algebraically independent if and only if the polynomials $p_1,\dots ,p_r$ are algebraically independent. 
\end{lemma}
Let $\operatorname{Res}_{\mathfrak g_{\bar 0}}:S(\g)\rightarrow S(\mathfrak g_{\bar 0})$ be the algebra homomorphism induced by the projection $\g\rightarrow \mathfrak g_{\bar 0}$. Equivalently, $\operatorname{Res}_{\mathfrak g_{\bar 0}}$ is the restriction of $\mathfrak g_{\bar 0}^*\subseteq\mathfrak g^*$, where $\mathfrak g_{\bar 0}^*$ is identified with the annihilator of $\mathfrak g_{\bar1}$. For $1\le k\le n$, set
\begin{equation}\label{eq:defp}
    p_k=\sigma_{2k}(C_{2k})\in S(\g)^{\g},\quad \bar p_k = \operatorname{Res}_{\mathfrak g_{\bar 0}}(p_k)\in S(\mathfrak g_{\bar 0})^{\mathfrak g_{\bar 0}}.
\end{equation}
Using the substitution $F(u)$ of the Lemma \ref{stru}, define $P_{k,i}\in S(\g_{\ell})$ by the identity
\begin{equation}\label{eq:defP}
p_k(F(u))=\sum_{i=0}^{2k\ell}P_{k,i}(F)u^i.
\end{equation}
The corresponding coefficient polynomials for $\bar p_k$ on $\mathfrak g_{\ell,\bar 0}^*$, the dual of $\mathfrak g_{\ell,\bar 0}$, will be denoted by $\bar P_{k,i}$.
\begin{theorem}\label{takiffind}
For \(1\le k\le n\) and \(0\le i\le\ell\), we have $$P_{k,i}=\sigma_{2k}\left(C_{2k}^{(2k\ell-i)}\right)\in S(\mathfrak g_\ell)^{\mathfrak g_\ell}.$$ The set $\left\{C_{2k}^{(2k\ell-i)}|1\le k\le n,0\le i\le \ell \right\}$ is algebraically independent.
\end{theorem}
\begin{proof}
With the notations of Lemma \ref{stru}, set $G(u)=\sum_{s=0}^{\ell}u^s\widetilde{f}_s$. Then $G(u)=u^\ell F\left(u^{-1}\right)$ and the homogeneity of $p_k$ of $2k$-degree imply
\begin{equation}\label{eq:pPeq}
\begin{aligned}
p_k(G(u))=&u^{2k\ell}p_k\left(F\left(u^{-1}\right)\right)
=u^{2k\ell}
\sum_{i=0}^{2k\ell}P_{k,i}(F)u^{-i}\\
=&\sum_{r=0}^{2k\ell}
P_{k,2k\ell-r}(F)u^r.
\end{aligned}
\end{equation}

On the other hand, taking $2k$-degree PBW components in \eqref{eq:Cmr} gives
\[
\sum_{r=0}^{2k\ell}
\sigma_{2k}\left(C_{2k}^{(r)}\right)u^r
=\sigma_{2k}\left(\operatorname{str}\left(X(u)^{2k}\right)\right)
=p_k(G(u)).
\]
Comparing with \eqref{eq:pPeq} yields
\begin{equation}\label{eq:CPeq}
    \sigma_{2k}\left(C_{2k}^{(r)}\right)=P_{k,2k\ell-r},\quad 0\leq r\leq 2k\ell.
\end{equation}

For $0\leq i\leq\ell$, let $z=C_{2k}^{(2k\ell-i)}$. 
By Proposition \ref{prop:incenter}, $z$ is central. For any homogeneous element $x\in \mathfrak g_\ell$, centrality yields $[x,z]=0$. The corresponding action on the associated graded algebra gives 
$$
    x\cdot \sigma_{2k} (z)=\sigma_{2k}([x,z])=0.
$$
Hence \eqref{eq:CPeq} gives $P_{k,i}=\sigma_{2k} (z)\in S(\mathfrak g_\ell)^{\mathfrak g_\ell}$.

By \eqref{eq:resC}, the restriction of $\bar{p}_k$ to the standard Cartan subalgebra is
\[
\operatorname{Res}_{\mathfrak h}(\bar p_k)=-2\sum_{j=1}^nF_{jj}^{2k},
\quad 1\le k\le n.
\]
These polynomials are algebraically independent by the Newton identities. It follows that $\bar p_1,\dots,\bar p_n$ are algebraically independent. Applying Lemma \ref{indep} to $\mathfrak g_{\bar 0}^*$, we conclude that
\[
\left\{\bar P_{k,i}\mid 1\leq k\leq n,\ 0\leq i\leq \ell\right\}
\]
is algebraically independent.
For $\xi=(\xi_0,\ldots,\xi_\ell)\in\mathfrak g_{\ell,\bar 0}^*$, the polynomial $\sum_{s=0}^{\ell}u^s\xi_{\ell-s}$ takes values in $\mathfrak g_{\bar 0}^*$, where $p_k$ agrees with $\bar p_k$. Comparing the coefficients of $u^i$ in the defining expansions, therefore, gives
\begin{equation}\label{eq:resP}
P_{k,i}|_{\mathfrak g_{\ell,\bar 0}^*}=\bar P_{k,i}.
\end{equation}
Consequently, \(P_{k,i}\) with \(1\le k\le n\) and \(0\le i\le\ell\) are also algebraically independent. In particular, each $P_{k,i}$ is nonzero. The identity \eqref{eq:CPeq} identifies these polynomials with the top degree components of the central elements $C_{2k}^{(2k\ell-i)}$. 

Suppose that a nonzero polynomial $Q\in \mathbb C\left[T_{k,i}|1\le k\le n,0\le i\le \ell\right]$ vanishes under substitution $T_{k,i}\mapsto C_{2k}^{(2k\ell-i)}$. Assign the weight $2k$ to $T_{k,i}$, and let $Q_d$ be the component of $Q$ of highest weighted $d$-degree. Since $C_{2k}^{(2k\ell-i)}$ has PBW $2k$-degree and the top degree component $P_{k,i}$, applying $\sigma_d$ to the relation $Q\left(C_{2k}^{(2k\ell-i)}\right)=0$ gives $Q_d(P_{k,i})=0.$
Since $Q_d\neq0$, this contradicts the algebraic independence of the $P_{k,i}$. Hence, the central elements
\[
\left\{C_{2k}^{(2k\ell-i)}|1\le k\le n,0\le i\le \ell\right\}
\]
are algebraically independent. This completes the proof.
\end{proof}
\subsection{The restriction isomorphism}

Since $\g_{\ell}= \mathfrak g_{\ell,\bar 0}\oplus \g_{\ell,\bar 1}$ as a superspace, its symmetric algebra decomposes as
\begin{equation}\label{eq:Scom}
S(\g_{\ell}^*)=S(\mathfrak g_{\ell,\bar 0}^*)\otimes \Lambda (\g_{\ell,\bar 1}^*).
\end{equation}
The restriction to the even subspace is the algebra homomorphism  
\begin{equation}\label{eq:Sre}
\operatorname{Res}:S(\mathfrak g_\ell^*)\longrightarrow S(\mathfrak g_{\ell,\bar 0}^*),\qquad F\mapsto F|_{\mathfrak g_{\ell,\bar 0}}.
\end{equation}
Under the identification \eqref{eq:Scom}, $\operatorname{Res}$ is the projection onto the component of exterior degree zero.
\begin{proposition}
    For the restriction map $\operatorname{Res}$, we have $$\operatorname{Res}\left(S(\mathfrak g_{\ell}^*)^{\mathfrak g_{\ell}}\right)\subseteq S(\mathfrak g_{\ell,\bar 0}^*)^{\mathfrak g_{\ell,\bar 0}}.$$
\end{proposition}
\begin{proof}
    Let $F\in S(\mathfrak g_{\ell}^*)^{\mathfrak g_{\ell}}$ and $a\in \mathfrak g_{\ell,\bar 0}$. Since $F$ is $\mathfrak g_{\ell}$-invariant, $a\cdot F=0$. The restriction map is $\mathfrak g_{\ell,\bar 0}$-equivariant, and hence
    $$
        a\cdot \operatorname{Res}(F)=\operatorname{Res}(a\cdot F)=0.
    $$
    Thus, $\operatorname{Res} (F)\in S(\mathfrak g_{\ell,\bar 0}^*)^{\mathfrak g_{\ell,\bar 0}}.$
\end{proof}
From now on, $\operatorname{Res}$ also denotes the restriction of \eqref{eq:Sre} to the invariant subalgebra. To prove its injectivity, we exploit the action of the odd part on polynomial superfunctions.

Since $V_{\bar 1}$ is a $\mathfrak g_{\bar 0}$-module. Consider the subset 
\[
\mathcal O_0=\{x_0\in\mathfrak g_{\bar 0}\mid x_0|_{V_{\bar 1}}\text{ is invertible}\}.
\]
This is a Zariski-open subset of \(\mathfrak g_{\bar 0}\), defined by the nonvanishing of \(\det_{V_{\bar1}}(x_0)\). To show that \(\mathcal O_0\) is nonempty, choose an element \(h_0\) in the standard Cartan subalgebra of \(\mathfrak g_{\bar 0}\) such that \(\varepsilon_i(h_0)\neq0\) for all \(1\le i\le n\). Since the eigenvalues of \(h_0\) on \(V_{\bar1}\) are \(\pm\varepsilon_i(h_0)\), its action on \(V_{\bar1}\) is invertible. Thus, \(\mathcal O_0\) is nonempty and, since the affine space \(\mathfrak g_{\bar 0}\) is irreducible, Zariski dense. Take the projection 
\[
\mathrm{Pr}_0:\mathfrak g_{\ell,\bar 0}\longrightarrow \mathfrak g_{\bar 0},
\quad
\sum_{i=0}^{\ell}x_it^i\mapsto x_0.
\]
Since $\mathrm{Pr}_0$ is a surjective linear map, $\mathcal O=\mathrm{Pr}_0^{-1}(\mathcal O_0)$ is a nonempty Zariski-open subset of $\mathfrak g_{\ell,\bar 0}$, and hence is dense.
\begin{definition}
    For an element $x=x_0+x_1t+\cdots+x_\ell t^\ell\in \mathcal O$, define the linear map
    $$
    T_x: \g_{\ell,\bar 1}\longrightarrow \g_{\ell,\bar 1},\quad y\mapsto[y,x].
    $$
\end{definition}
\begin{lemma}\label{Tx}
    The map $T_x$ is a linear isomorphism. In particular, for every $v\in \g_{\ell,\bar 1}$, there exists an element $y\in \g_{\ell,\bar 1}$ that satisfies $T_x(y)=[y,x]=v$.
\end{lemma}
\begin{proof}
    Suppose $y=\sum\limits_{r=0}^{\ell}y_rt^r$ and $v=\sum\limits_{r=0}^{\ell}v_rt^r$. Equating coefficients in $[y,x]=v$ gives 
    \begin{equation}\label{eq:vreq}
    v_r=[y_r,x_0]+\sum_{\substack{a+b=r\\a<r}}[y_a,x_b].
    \end{equation}
    The map $\g_{\bar 1}\rightarrow \g_{\bar 1}$ given by $z\mapsto[z,x_0]$ is invertible because $\g_{\bar 1}\cong V_{\bar 1}$ as $\mathfrak g_{\bar 0}$-modules and $x_0|_{V_{\bar 1}}$ is invertible. For $r=0$, there is a unique $y_0$ determined by the equation \eqref{eq:vreq}. Once $y_0,\dots,y_{r-1}$ are known, it determines $y_r$ uniquely through 
    $$
    [y_r,x_0]=v_r-\sum_{\substack{a+b=r\\a<r}}[y_a,x_b].
    $$
    Induction on $r$ produces a unique $y\in \g_{\ell,\bar 1}$ for every $v\in \g_{\ell,\bar 1}$. Thus, $T_x$ is bijective.
\end{proof}
Set $s=\operatorname{dim}\mathfrak g_{\ell,\bar 0}$ and $M=\operatorname{dim}\g_{\ell,\bar{1}}$. Choose homogeneous bases $\{a_1,\ldots,a_s\}$ of \(\mathfrak g_{\ell,\bar 0}\) and $\{v_1,\ldots,v_M\}$ of \(\g_{\ell,\bar 1}\) with dual coordinates $\{x_1,\ldots,x_s\}$ and $\{\theta_1,\ldots,\theta_M\}$. Then
$$
    S(\mathfrak g_\ell^*)=\mathbb C[x_1,\ldots,x_s]\otimes\Lambda(\theta_1,\ldots,\theta_M).
$$
\begin{definition}\label{def:Der}
    For $y\in \g_{\ell,\bar 1}$, let $D_y$ be the odd superderivation of $S(\mathfrak g_\ell^*)$ induced by the coadjoint action of $y$. For homogeneous $\alpha\in \mathfrak g_\ell^*$, set 
    $$
    (D_y \alpha )(z) = -(-1)^{|\alpha |}\alpha ([y,z]),\quad z\in \mathfrak g_{\ell},
    $$
    and extend it to $S(\g_{\ell}^*)$ by the super-Leibniz rule
    $$
    D_y(FG)=(D_yF)G+(-1)^{|F|}F(D_yG)
    $$
    for homogeneous elements $F,G\in S(\g^*_{\ell})$. 
\end{definition}
Write the brackets in the chosen bases as follows 
\begin{equation}\label{eq:strucon}
    [y,a_\mu]=\sum_{i=1}^MA_{i\mu}(y)v_i,\qquad 
    [y,v_i]=\sum_{\mu=1}^sB_{\mu i}(y)a_\mu.
\end{equation}
Since $x_{\mu}$ is even and $\theta_i$ is odd, Definition \ref{def:Der} and \eqref{eq:strucon} give 
$$
    D_y(x_{\mu})=-\sum_{i=1}^{M}B_{\mu i}(y)\theta_i,\qquad D_y(\theta_{i})=\sum_{\mu=1}^{s}A_{i\mu }(y)x_\mu .
$$
In these coordinates, the odd derivation $D_y$ has the following expression \cite[Section 4.4]{varadarajan2004supersymmetry}. That is
\begin{equation}\label{eq:derdecom}
\begin{aligned}
    D_y=&\sum_{\mu=1}^sD_y(x_{\mu})\frac{\partial}{\partial x_{\mu}}+\sum_{i=1}^MD_y(\theta_{i})\frac{\partial}{\partial \theta _{i}}\\
    =&\underbrace{\sum_{i=1}^M\left(\sum_{\mu=1}^sA_{i\mu}(y)x_\mu\right)\frac{\partial}{\partial\theta_i}}_{\displaystyle D_y^{-}}+\underbrace{\left(-\sum_{\mu=1}^s\left(\sum_{i=1}^MB_{\mu i}(y)\theta_i\right)\frac{\partial}{\partial x_\mu}\right)}_{\displaystyle D_y^+}.\\
    =&D_y^{-}+D_{y}^+.
\end{aligned}
\end{equation}
\begin{remark}\label{one}
    In the decomposition \eqref{eq:derdecom}, the operator $D_y^{-}$ lowers exterior degree by one, whereas $D_{y}^+$ raises it by one. 
\end{remark}
\begin{lemma}\label{lem:D-}
    Let $q\ge 0$, $\xi\in \mathfrak g_{\ell,\bar 0},$ $y,v_1,\dots ,v_q\in \g_{\ell,\bar 1}$, and $G\in S(\mathfrak g_{\ell,\bar 0}^*)\otimes\Lambda^{q+1}(\g_{\ell,\bar 1}^*)$. 
    \begin{itemize}
        \item  When $q=0$, we have $(D_y^-G)(\xi)=G(\xi)\left([y,\xi]\right).$
    \item When $q\ge 1$, we have  
    $
    \left((D_y^-G)(\xi)\right)(v_1,\ldots,v_q)=G(\xi)\left([y,\xi],v_1,\ldots,v_q\right).
    $
    \end{itemize}
\end{lemma}
\begin{proof}
For $q=0$, we have 
    $$
    (D_y^-G)(\xi)=f(\xi)\theta_{i_0}([y,\xi])
    =G(\xi)([y,\xi]).
    $$
    For $q\geq1$, by linearity, it suffices to consider $G=f\theta_{i_0}\wedge\cdots\wedge\theta_{i_q}$ where $f\in S(\mathfrak g_{\ell,\bar 0}^*)$. For $q\ge 1$, since $\xi=\sum_{\mu=1}^sx_{\mu}(\xi)a_{\mu}$, equations \eqref{eq:strucon} and \eqref{eq:derdecom} imply
    \begin{align*}
    &((D_y^-G)(\xi))(v_1,\dots ,v_q)\\
    =&f(\xi)\sum_{r=0}^{q}(-1)^r\left(\sum_{j=1}^M\sum_{\mu=1}^sA_{j\mu}(y)x_{\mu}(\xi)\delta_{j,i_r}\right)\left(\theta_{i_0}\wedge\cdots\wedge\widehat{\theta}_{i_r}\wedge\cdots\wedge\theta_{i_q}\right)(v_1,\dots ,v_q)\\
    =&f(\xi)\sum_{r=0}^{q}(-1)^r\left(\sum_{\mu=1}^sA_{i_r\mu}(y)x_{\mu}(\xi)\right)\left(\theta_{i_0}\wedge\cdots\wedge\widehat{\theta}_{i_r}\wedge\cdots\wedge\theta_{i_q}\right)(v_1,\dots ,v_q)\\
    =&f(\xi)\sum_{r=0}^{q}(-1)^r\theta_{i_r}([y,\xi])\left(\theta_{i_0}\wedge\cdots\wedge\widehat{\theta}_{i_r}\wedge\cdots\wedge\theta_{i_q}\right)(v_1,\dots ,v_q)\\
    =&G(\xi)([y,\xi],v_1,\dots ,v_q),
    \end{align*}
    where the hat denotes omission.
\end{proof}
\begin{lemma}\label{inj}
    The restriction homomorphism $\operatorname{Res}: S(\mathfrak g_{\ell}^*)^{\mathfrak g_{\ell}}\rightarrow S(\mathfrak g_{\ell,\bar 0}^*)^{\mathfrak g_{\ell,\bar 0}}$ is injective. 
\end{lemma}
\begin{proof}
    Suppose $F\in \ker (\operatorname{Res})$. Decompose $F$ according to exterior degree:
    $$
    F=\sum_{q=0}^MF_{q},\quad F_q\in S(\mathfrak g_{\ell,\bar 0}^*)\otimes \Lambda^q(\g_{\ell,\bar 1}^*).
    $$
    We have $\operatorname{Res}F=F_0=0$. Which implies $D_yF=0$ for every $y\in \g_{\ell,\bar 1}$ by invariance. We adopt the convention $F_{-1}=0$. By \eqref{eq:derdecom}, the component of exterior $q$-degree of this equation is
    \begin{equation}\label{eq:derF}
    D_y^{-}F_{q+1}+D_{y}^{+}F_{q-1}=0, \quad 0\le q<M.
    \end{equation}

    We prove by induction on $q$ that every $F_q=0$ for $0\leq q\le M$. For $q=0$, this case has already been proved. Suppose that \(0\le q<M\) and that $F_0=\cdots =F_q=0$. Fix \(x\in \mathcal O\). By Lemma \ref{lem:D-} and \eqref{eq:derF}, we have 
    $$
    F_{q+1}(x)([y,x],v_1,\ldots,v_q)=0,\quad\text{for any }y,v_1,\ldots,v_q\in \g_{\ell,\bar 1}.
    $$
    By Lemma \ref{Tx}, every $v_0\in \g_{\ell,\bar 1}$ can be written as \(v_0=[y,x]\) for some $y\in \g_{\ell,\bar 1}$. Hence, for arbitrary \(v_0,\ldots,v_q\in \g_{\ell,\bar 1}\) we obtain
    \[
    F_{q+1}(x)(v_0,\ldots,v_q)=0.
    \]
    Thus \(F_{q+1}(x)=0\) for every $x\in \mathcal O$. As \(\mathcal O\) is Zariski dense in \(\mathfrak g_{\ell,\bar 0}\), all the polynomial coefficients of \(F_{q+1}\) are zero. Hence \(F_{q+1}=0\), completing the induction.

    It follows that \(F=0\). Therefore, the restriction homomorphism is injective.
\end{proof}
\begin{lemma}\label{sur}
    The restriction homomorphism $\operatorname{Res}:S(\mathfrak g_{\ell}^*)^{\mathfrak g_{\ell}}\rightarrow S(\mathfrak g_{\ell,\bar 0}^*)^{\mathfrak g_{\ell,\bar 0}} $ is surjective. 
\end{lemma}
\begin{proof}
    Recall the polynomials $p_k\in S(\g)^{\g}$ defined in \eqref{eq:defp} and their restrictions $\bar p_k\in S(\mathfrak g_{\bar 0})^{\mathfrak g_{\bar 0}}$. By \eqref{eq:resC}, $\operatorname{Res}_{\mathfrak h}(\bar p_k)=-2\sum_{j=1}^nF_{jj}^{2k}$.
    The Weyl group of $\mathfrak g_{\bar 0}$ acts by signed permutations of the Cartan coordinates. The Newton identities therefore imply that these restrictions generate \(S(\mathfrak h^*)^W\). The classical Chevalley restriction theorem for \(\mathfrak g_{\bar 0}\) yields
    \begin{equation}\label{eq:Ykge}
    S(\mathfrak g_{\bar 0})^{\mathfrak g_{\bar 0}}=\mathbb C\left[\bar p_1,...,\bar p_n\right].
    \end{equation}
    By \cite[\S 3.4]{rais1992index}, the algebra generated by the coefficients of $u^0,\dots,u^\ell$ is independent of the choice of basic generators of $S(\mathfrak g_{\bar 0})^{\mathfrak g_{\bar 0}}$.
    Applying \cite[Theorem 4.5]{rais1992index} to the generators in \eqref{eq:Ykge}, we have
    \begin{equation}\label{eq:Yklge}
        S(\mathfrak g_{\ell,\bar 0})^{\mathfrak g_{\ell,\bar 0}}=\mathbb C\left[\bar P_{k,i}\mid1\leq k\leq n,\ 0\leq i\leq \ell\right].
    \end{equation}
    By the definition of the coefficient polynomials, the restriction map satisfies
    \[
        \operatorname{Res}(P_{k,i})=\bar P_{k,i}.
    \]
    Theorem \ref{takiffind} shows that $P_{k,i}\in S(\mathfrak g_\ell)^{\g_{\ell}}$ for each $k,i$ in the stated range. Thus, all generators in \eqref{eq:Yklge} are in the image of $\operatorname{Res}$. Hence, it is surjective. 
\end{proof}
\begin{theorem}\label{theo:Yglge}
    The restriction homomorphism $\operatorname{Res}:S(\mathfrak g_{\ell}^*)^{\mathfrak g_{\ell}}\rightarrow S(\mathfrak g_{\ell,\bar 0}^*)^{\mathfrak g_{\ell,\bar 0}} $ is an isomorphism. Furthermore, $S(\g_{\ell})^{\g_{\ell}}$ is the polynomial algebra freely generated by the elements $P_{k,i},\,1\le k\le n$ and $0\le i\le \ell$.
\end{theorem}
\begin{proof}
    The first part of the theorem follows from the Lemmas \ref{inj} and \ref{sur}. Since $\operatorname{Res}(P_{k,i})=\bar P_{k,i}$ and $\bar P_{k,i}, 1\le k\le n, 0\le i\le \ell,$ freely generate $S(\mathfrak g_{\ell,\bar 0})^{\mathfrak g_{\ell,\bar 0}}$ by \eqref{eq:Yklge}, thus $P_{k,i}$ freely generate $S(\mathfrak g_{\ell})^{\mathfrak g_{\ell}}$.
\end{proof}
We now apply Theorem \ref{theo:Yglge} to determine $\mathcal Z(\g_{\ell})$.
\begin{theorem}\label{main}
    The center $\mathcal Z(\g_{\ell})$ is the polynomial algebra freely generated by the elements 
    $$
    C_{2k}^{(2k\ell-i)},\qquad  1\le k\le n,\, 0 \leq i \leq \ell.
    $$
    Consequently, the assignment $C_{2k}^{(2k\ell-i)}\mapsto P_{k,i}$ extends uniquely to a filtered algebra isomorphism 
    $$
    \mathcal Z(\mathfrak g_\ell)\cong S(\mathfrak g_\ell)^{\mathfrak g_\ell}.
    $$   
\end{theorem}
\begin{proof}
Let 
    \begin{equation}\label{eq:defA}
    A=\mathbb C\left[C_{2k}^{(2k\ell-i)}|1\leq k\leq n,0\leq i\leq \ell\right].
    \end{equation}
    By Proposition \ref{prop:incenter}, $A\subseteq \mathcal Z(\g_{\ell})$. The generators in \eqref{eq:defA} are algebraically independent by Theorem \ref{takiffind}. It remains to prove that $A=\mathcal Z(\g_{\ell})$. 

    Let $\{\mathcal Z(\g_{\ell})\cap F_k\U(\g_{\ell})\}_{k\ge 0}$ and $\{A\cap F_k\U(\g_{\ell})\}_{k\ge 0}$ be the filtrations on $\mathcal Z(\g_{\ell})$ and $A$, respectively, induced by the PBW filtration on $\U(\g_{\ell})$. For every $z\in \mathcal Z(\g_{\ell})\cap F_d\U(\g_{\ell})$ and homogeneous $x\in \g_{\ell}$, we have $[x,z]=0$. Since the adjoint action preserves the PBW filtration,
    \[
    x\cdot\sigma_d(z)=\sigma_d([x,z])=0.
    \]  
 Thus
    \begin{equation}\label{eq:grZsub}
    \operatorname{gr}\mathcal Z(\g_{\ell})\subseteq S(\mathfrak g_\ell)^{\mathfrak g_\ell}.
    \end{equation}
    By \eqref{eq:CPeq}, each generator $P_{k,i}$ of the invariant algebra is the top degree component of an element of $A$. Explicitly,
    $$
    P_{k,i}=\sigma_{2k}\left(C_{2k}^{(2k\ell-i)}\right)\in \operatorname{gr}A.
    $$
    Theorem \ref{theo:Yglge} and \eqref{eq:grZsub} therefore give the chain of inclusions
    $$
    S(\g_{\ell})^{\g_{\ell}}=\mathbb C\left[P_{k,i}|1\le k\le n, 0\le i\le \ell\right]\subseteq \operatorname{gr}A\subseteq \operatorname{gr}\mathcal Z(\g_{\ell})\subseteq S(\g_{\ell})^{\g_{\ell}}.
    $$
    All inclusions are consequently equalities, and we obtain
    \begin{equation}\label{eq:AZS}
    \operatorname{gr}A=\operatorname{gr}\mathcal Z(\g_{\ell})=S(\mathfrak g_\ell)^{\mathfrak g_\ell}.
    \end{equation} 
    
    Then we prove $A=\mathcal Z(\g_{\ell})$ by induction on PBW degree. The $0$-degree case follows from $F_0\U(\g_{\ell}) = \mathbb{C}\subseteq A $. Assume that every central element of degree less than $d$ lies in $A$. Let $z\in \mathcal Z(\g_{\ell})$ have $d$-degree. By \eqref{eq:AZS}, $\operatorname{gr}_dA=\operatorname{gr}_d\mathcal Z(\g_{\ell})$, so there exists $a\in A$ with $\sigma_d(a)=\sigma_d(z)$. Then $z-a\in \mathcal Z(\g_{\ell})\cap F_{d-1}\U(\g_{\ell})$. By induction, $z-a\in A$, and therefore $z\in A$. This proves $\mathcal Z(\g_{\ell}) \subseteq A$, so
    $$
    \mathcal Z(\mathfrak{g}_\ell) = A= \mathbb{C}\left[C_{2k}^{(2k\ell-i)}|1\le k\le n,0 \leq i \leq \ell\right].
    $$
    
 Therefore, elements $C_{2k}^{(2k\ell-i)}$, with $1\le k\le n$ and $0\le i\le \ell$, freely generate $\mathcal Z(\g_{\ell})$. By Theorem \ref{theo:Yglge}, the corresponding elements $P_{k,i}$ freely generate $S(\g_{\ell})^{\g_{\ell}}$. Hence, the assignment $C_{2k}^{(2k\ell-i)}\mapsto P_{k,i}$ extends uniquely to an algebra isomorphism $\Phi:\mathcal{Z}(\mathfrak g_\ell)\rightarrow S(\mathfrak g_\ell)^{\g_{\ell}}$. 
    
    To verify that $\Phi$ is a filtered isomorphism, give \(T_{k,i}\) weight \(2k\). Let \(0\ne f_T\in\mathbb C[T_{k,i}]\), and let \((f_T)_d\) be its homogeneous component with the highest weight, of weight \(d\). Since \(\sigma_{2k}\left(C_{2k}^{(2k\ell-i)}\right)=P_{k,i}\), we have 
    \[
        \sigma_d\left(f_T\left(C_{2k}^{(2k\ell-i)}\right)\right)=(f_T)_d(P_{k,i})\neq 0,
    \]
    where the nonvanishing follows from the algebraic independence of the \(P_{k,i}\). Since each \(P_{k,i}\) is homogeneous of $2k$-degree, \((f_T)_d(P_{k,i})\) is the $d$-degree component of \(\Phi\left(f_T\left(C_{2k}^{(2k\ell-i)}\right)\right)=f_T(P_{k,i})\). Hence, \(\Phi\left(f_T\left(C_{2k}^{(2k\ell-i)}\right)\right)\) also has $d$-degree. It follows that \(\Phi\) and its inverse both preserve the respective filtrations.
\end{proof}
\begin{remark}
The isomorphism \(\Phi\) is the inverse of the Duflo isomorphism
\[
D=\operatorname{sym}\circ q(\partial)\colon
S(\mathfrak g_\ell)^{\mathfrak g_\ell}
\longrightarrow \mathcal Z(\mathfrak g_\ell),
\]
where \(\operatorname{sym}\) is the PBW symmetrization map and \(q(\partial)\) is the differential operator of constant-coefficients associated with the formal power series \(q\) in \cite[Section 5.3]{ADS}.

Indeed, since \(q(0)=1\), we have $\sigma_{2k}(D(P_{k,i}))=P_{k,i}=\sigma_{2k}\left(C_{2k}^{(2k\ell-i)}\right).$
Thus \(z=D(P_{k,i})-C_{2k}^{(2k\ell-i)}\) lies in the \(t\)-degree $2k\ell-i$ component of $\mathcal Z(\g_{\ell})\cap F_{2k-1}\U(\g_{\ell})$. By Theorem \ref{theo:Yglge} and \eqref{eq:AZS}, \(\operatorname{gr}\mathcal Z(\mathfrak g_\ell)\) is concentrated in even degrees. Hence \(z\in F_{2k-2}\U(\mathfrak g_\ell)\). Since every PBW monomial in this space has \(t\)-degree at most \((2k-2)\ell\), while $$(2k-2)\ell<(2k-1)\ell\leq  2k\ell-i,$$
we obtain \(z=0\). Therefore, $D(P_{k,i})=C_{2k}^{(2k\ell-i)}$ for all \(1\leq k\leq n\) and \(0\leq i\leq\ell\), proving that \(\Phi=D^{-1}\).
\end{remark}
Finally, we give an example to end this section.
\begin{example}
    Let $n=\ell=1$. We have 
    $$
    X=
    \begin{pmatrix}
        F_{11}&F_{21}&F_{31}\\
        -F_{12}&0&F_{21}\\
        F_{13}&F_{12}&-F_{11}
    \end{pmatrix},\qquad X(u)=X^{(0)}+X^{(1)}u.
    $$
    By Theorem \ref{main}, the coefficients $C_2^{(1)}$ and $C_2^{(2)}$ of $u$ and $u^2$, respectively, in $\operatorname{str}\left(X(u)^2)\right)$ freely generate $\mathcal Z(\mathfrak {osp}(1|2)_{1})$. Then
    \[
    \begin{gathered}
    C_2^{(1)}=-2\left(2F_{11}^{(0)}F_{11}^{(1)}+2F_{11}^{(1)}
     +F_{31}^{(0)}F_{13}^{(1)}
      +F_{31}^{(1)}F_{13}^{(0)}
     +2F_{21}^{(0)}F_{12}^{(1)}
      +2F_{21}^{(1)}F_{12}^{(0)}\right),\\
      C_2^{(2)}=-2\left(\bigl(F_{11}^{(1)}\bigr)^2
      +F_{31}^{(1)}F_{13}^{(1)}
      +2F_{21}^{(1)}F_{12}^{(1)}\right).
    \end{gathered}
\]
Set $e=\frac{1}{2}F_{13},f=\frac{1}{2}F_{31},h=F_{11},E=F_{12}$ and $F=F_{21}$. Then, we have 
\[
\begin{gathered}
    C_2^{(1)}=-4z_2,\quad C_2^{(2)}=-2z_1,
    \end{gathered}\]
where $z_1, z_2$ are generators obtained in \cite[Proposition 2.4]{TakiffWhittaker2026}.
\end{example}

\section{Harish-Chandra Homomorphism for $\U(\g_{\ell})$}\label{sec:HC}
By the PBW theorem, there is a vector space decomposition 
$$
\U(\g_{\ell})=\U(\mathfrak h_{\ell})\oplus(\mathfrak n^-_{\ell}\U(\g_{\ell})+\U(\g_{\ell})\mathfrak n^+_{\ell}).
$$
Let $\pi_{\ell}:\U(\g_{\ell})\rightarrow \U(\mathfrak h_{\ell})\cong S(\mathfrak h_{\ell})$ be the projection associated with this decomposition. Define the Harish-Chandra homomorphism, see \cite[Section 2.5.2]{CW2025} for more details, 
$$
\psi_{\ell}:\mathcal Z(\g_{\ell})\longrightarrow S(\mathfrak h_{\ell}),\quad \psi_{\ell}(z)(\mu)=\pi_{\ell}(z)(\mu-\varrho_{\ell}),
$$
where $\varrho_{\ell}=((\ell+1)\varrho,0,\dots,0)$. 

For each $\lambda\in\mathfrak h_\ell^*$, let $M_\ell(\lambda)=\U(\mathfrak g_\ell)\otimes_{\U(\mathfrak b_\ell)}\mathbb C_\lambda$ be the Verma module of highest weight $\lambda$ with highest weight vector $v_{\lambda}$, where $\mathfrak b_\ell=\mathfrak h_\ell\oplus\mathfrak n_\ell^+$ and $\mathbb C_\lambda=\mathbb C1_\lambda$ is the one-dimensional $\mathfrak b_\ell$-module on which $\mathfrak h_\ell$ acts by $\lambda$ and $\mathfrak n_\ell^+$ acts trivially.
\begin{proposition}
     Let $v_\lambda^\ell$ be the highest-weight vector of $M_{\ell}(\lambda)$. Then
    $$
    zv_{\lambda}^{\ell}=\pi_{\ell}(z)(\lambda)v_{\lambda}^{\ell},\quad \forall z\in \mathcal Z(\g_{\ell}).
    $$
    
\end{proposition}
\begin{proof}
    Each PBW monomial is a weight vector for $\mathfrak h\otimes 1$. Since $z$ commutes with $\mathfrak h\otimes 1$, only monomials of weight zero occur in its PBW expansion. 
    
    Every monomial containing a positive root vector annihilates $v_{\lambda}^{\ell}$. Among the remaining monomials, any monomial containing a negative root vector has weight $-(\alpha_1+\cdots+\alpha_s)\ne 0$, where $s\ge 1$ and each $\alpha_j$ is a positive root. Thus, only Cartan monomials contribute to $zv_{\lambda}^{\ell}$. Therefore, we have 
    $$
    zv_{\lambda}^{\ell}=\pi_{\ell}(z)(\lambda)v_{\lambda}^{\ell}.
    $$
\end{proof}
In particular, for all $z,z'\in \mathcal{Z}(\g_{\ell})$, we have 
$$
\pi_{\ell}(zz')(\lambda)v_{\lambda}^{\ell}=zz'v_{\lambda}^{\ell}=\pi_{\ell}(z)(\lambda)\pi_{\ell}(z')(\lambda)v^{\ell}_{\lambda}.
$$
Hence, the restriction of $\pi_{\ell}$ to the center is an algebra homomorphism. The central character of $M_{\ell}(\lambda)$ is therefore given by  
$$
\chi_{\lambda}^{\ell}(z)=\pi_{\ell}(z)(\lambda)=\psi_{\ell}(z)(\lambda+\varrho_{\ell}).
$$
\begin{remark}
    It is worth pointing out that not every central character of Takiff superalgebra is of the form $\chi_{\lambda}^{\ell}$, see in \cite[Remark 17]{CW2025}.
\end{remark}
\subsection{Image of the Harish-Chandra Homomorphism}
Denote $H_j=F_{jj}$. By \eqref{eq:resC}, the polynomial $\gamma_k=\operatorname{Res}_{\mathfrak h}(\sigma(C_{2k}))$ is given by 
$$
\gamma_k(\nu)=-2\sum_{i=1}^n\nu(H_{i})^{2k},\quad \nu\in \mathfrak h^*,\quad 1\le k\le n.
$$

For $\lambda\in \mathfrak h_{\ell}^*$, denote $\lambda=(\lambda_0,\dots ,\lambda_{\ell})$, where $\lambda_r(h)=\lambda(h^{(r)})$ for $h\in \mathfrak h$. Set $\lambda(u)=\sum_{s=0}^{\ell}u^s\lambda_{\ell-s}$. For a polynomial $f$ and an integer $i\geq 0$, we denote $\left[u^i\right]f$ for the coefficient of $u^i$ in $f$. Define $Q_{k,i}\in S(\mathfrak h_{\ell})$ by
\begin{equation}\label{eq:Qkidef}
Q_{k,i}(\lambda)=\left[u^i\right]\gamma_k(\lambda(u))=-2\left[u^i\right]\sum_{j=1}^n
\left(\sum_{s=0}^{\ell}u^s\lambda_{\ell-s}(H_j)\right)^{2k}.
\end{equation}
In particular, 
\begin{equation}\label{eq:Qk0}
Q_{k,0}(\lambda)=-2\sum_{j=1}^n\left(\lambda\left(H_j^{(\ell)}\right)\right)^{2k}.
\end{equation}

Let $\operatorname{Res}_{\mathfrak h_\ell}\colon S(\mathfrak g_\ell)\rightarrow S(\mathfrak h_\ell)$ be the algebra homomorphism induced by the projection of $\mathfrak g_\ell$ onto $\mathfrak h_\ell$ along $\mathfrak n_\ell^-\oplus\mathfrak n_\ell^+$. By \eqref{eq:resC} and \eqref{eq:defP}, we have
\begin{equation}\label{eq:QPre=}
Q_{k,i}=\operatorname{Res}_{\mathfrak h_{\ell}}(P_{k,i}),\qquad 1\le k\le n,\quad 0\le i\le \ell.
\end{equation}
Set $\mathcal Q_{\ell}=\mathbb C[Q_{k,i}|1\le k\le n,0\le i\le \ell]\subseteq S(\mathfrak h_{\ell}).$
\begin{lemma}\label{lem:Clow}
    For $1\le k\le n$ and $\nu\in \mathfrak h^*$, we have 
    $$
    [\pi_0(C_{2k})]_{2k-1}(\nu)=-4k\sum_{j=1}^n\nu(H_j)^{2k-1}\varrho(H_j).
    $$
\end{lemma}
\begin{proof}
    Let $f_k=\psi(C_{2k})$ as in the proof of Theorem \ref{lie}. Then $\pi_0(C_{2k})(\nu)=f_k(\nu+\varrho)$.
    
    We have $f_k(\nu)=f_k(-\nu)$ which implies that $f_k$ has only even-degree homogeneous components. Its $2k$-degree component is $\gamma_k$, so $\deg(f_k-\gamma_k)\le2k-2$. It follows that $[f_k(\nu+\varrho)]_{2k-1}=[\gamma_k(\nu+\varrho)]_{2k-1}$. Hence, we have
    $$
    [\pi_0(C_{2k})(\nu)]_{2k-1}=[\gamma_k(\nu+\varrho)]_{2k-1}=-4k\sum_{j=1}^n\nu(H_j)^{2k-1}\varrho(H_j).
    $$
\end{proof}
\begin{lemma}\label{lem:piCQ}
    For $1\le k\le n$ and $\lambda\in \mathfrak h_{\ell}^*$, we have
    $$
    \pi_\ell\!\left(C_{2k}^{(2k\ell-i)}\right)(\lambda)=
    \begin{cases}
    Q_{k,i}(\lambda),&0\leq i<\ell,\\
    Q_{k,\ell}(\lambda)-4k(\ell+1)\sum_{j=1}^n\lambda_{\ell}(H_j)^{2k-1}\varrho(H_j),&i=\ell.
\end{cases}
    $$
\end{lemma}
\begin{proof}
    Fix an ordered homogeneous basis of \(\mathfrak g\) consisting of root vectors and Cartan elements, with the basis elements of \(\mathfrak n^-\), \(\mathfrak h\) and \(\mathfrak n^+\) arranged in this order. Equip the induced homogeneous basis of \(\mathfrak g_\ell\) with the lexicographic order given by
    \[
    x^{(r)}<y^{(s)}\iff  x<y\quad\text{or}\quad (x=y\text{ and }r<s).
    \]
    
    Similar to the argument in PBW theorem, we reorder the elements by the following procedure. We successively replace the pair \(x^{(r)}y^{(s)}\) that is out of order by $(-1)^{|x||y|}y^{(s)}x^{(r)}+[x^{(r)},y^{(s)}]$, and replace any pair of identical odd basis elements by $x^{(r)}x^{(r)}=\frac12[x^{(r)},x^{(r)}]$. We use the same procedure for \(\mathfrak g\).
    
    Expand $C_{2k}$ as a linear combination of words $y_1\cdots y_{2k}$, where each $y_j$ is a Cartan element or a homogeneous root vector. By \eqref{eq:Cmr}, the contribution of such a word to $C_{2k}^{(2k\ell-i)}$ is the sum, with its original coefficient, of the words 
    $$
    y_1^{(s_1)}\dots y_{2k}^{(s_{2k})},\quad 0\le s_j\le \ell,\quad \sum_{j=1}^{2k}s_j=2k\ell-i.
    $$
    In the reordering process, each nonzero superbracket preserves the total $t$-degree and decreases the length by one. By \eqref{eq:CPeq} and \eqref{eq:QPre=}, the Cartan component of length $2k$ of $C_{2k}^{(2k\ell-i)}$ is $Q_{k,i}$. 
    
    If $0\le i<\ell$, then $(2k-1)\ell<2k\ell-i$. Since a term of length $d$ has total $t$-degree at most $d\ell$, no term of length at most $2k-1$ can occur. Consequently, 
    $$
    \pi_{\ell}\left(C_{2k}^{(2k\ell-i)}\right)=Q_{k,i}.
    $$
    
    Suppose that $i=\ell$. The total $t$-degree is $(2k-1)\ell$. Thus every term of length less than $2k$ has length exactly $2k-1$, and all its factors lie in $\mathfrak g\otimes t^{\ell}$. Such a term is obtained by taking exactly one superbracket. For it to survive the Cartan projection, the two bracketed factors must be root vectors of opposite roots, and the other $2k-2$ factors must be Cartan elements. 
    
    Fix a word $y_1\cdots y_{2k}$ in the expansion of $C_{2k}$ and the two positions $a,b$ whose superbracket contributes to $[\pi_0(C_{2k})]_{2k-1}$. In the Takiff expansion, for $j\ne a,b$, $s_j=\ell$, and the elements  $y_a^{(s_a)}$ and  $y_b^{(s_b)}$ must satisfy $s_a+s_b=\ell$. Their possible assignments are precisely 
    $$
    (s_a,s_b)=(0,\ell),(1,\ell-1),\dots ,(\ell,0).
    $$
    Each assignment gives the same superbracket $\left[y_a^{(s_a)},y_b^{(s_b)}\right]=[y_a,y_b]^{(\ell)}$.

    Therefore, for fixed $y_1,\dots ,y_{2k}$ and $a,b$, the $\ell+1$ corresponding terms give the same contribution to $\left[\pi_{\ell}\left(C_{2k}^{(2k\ell-i)}\right)\right]_{2k-1}$. Omitting the powers of $t$ recovers the original contribution to $\left[\pi_0(C_{2k})\right]_{2k-1}$ is the same in each case. Hence, after evaluation at $\lambda$ and summation over all such words and pairs of positions, Lemma \ref{lem:Clow} gives
    \begin{align*}
    \left[\pi_{\ell}\left(C_{2k}^{(2k\ell-i)}\right)\right]_{2k-1}(\lambda)=&(\ell+1)[\pi_{0}(C_{2k})]_{2k-1}(\lambda_{\ell})\\=&-4k(\ell+1)\sum_{j=1}^{n}\lambda_\ell(H_j)^{2k-1}\varrho(H_j).
    \end{align*}    
    Adding the contribution $Q_{k,\ell}(\lambda)$ of length $2k$ proves the formula.
\end{proof}
\begin{theorem}\label{theo:twHCeq}
    Let $\ell \ge 1$. For any $1 \le k \le n$ and $0 \le i \le \ell$, the  Harish–Chandra homomorphism satisfies
    $$\psi_\ell\left(C_{2k}^{(2k\ell-i)}\right)=Q_{k,i}.
    $$
    The polynomials $Q_{k,i}$ are algebraically independent, and $\psi_\ell$ induces a filtered algebra isomorphism
    $$
    \psi_\ell: \mathcal Z(\g_{\ell})\longrightarrow \mathcal Q_\ell.
    $$
\end{theorem}
\begin{proof}
    By \eqref{eq:Qkidef}, we have 
    $$
    Q_{k,i}(\lambda-\varrho_{\ell})=-2\left[u^i\right]\left(\sum_{j=1}^n\left(\lambda(u)(H_j)-(\ell+1)u^\ell\varrho(H_j)\right)^{2k}\right).
    $$

    For $0 \le i < \ell$, every product containing the shift term $(\ell+1)u^\ell\varrho(H_j)$ has $u$-degree at least $\ell$. Therefore, the coefficient of $u^i$ remains unchanged. By Lemma \ref{lem:piCQ},
    $$
    \psi_\ell\left(C_{2k}^{(2k\ell-i)}\right)(\lambda)
=\pi_\ell\left(C_{2k}^{(2k\ell-i)}\right)(\lambda-\varrho_\ell)=Q_{k,i}(\lambda-\varrho_{\ell})
=Q_{k,i}(\lambda).
    $$

    For $i=\ell$, the shift contributes to the coefficient of $u^{\ell}$ precisely when one of the $2k$ factors supplies $-(\ell+1)u^{\ell}\varrho(H_j)$ and each of the remaining $2k-1$ factors supplies the constant term $\lambda_{\ell}(H_j)$. Hence \eqref{eq:Qkidef} gives 
    $$
    Q_{k,\ell}(\lambda-\varrho_{\ell})=Q_{k,\ell}(\lambda)+4k(\ell+1)\sum_{j=1}^n\lambda_{\ell}(H_j)^{2k-1}\varrho(H_j).
    $$
    Therefore, by applying Lemma \ref{lem:piCQ} at $\lambda-\varrho_{\ell}$, we obtain that
    \begin{align*}
    \psi_\ell\left(C_{2k}^{(2k\ell-i)}\right)(\lambda)
&=\pi_\ell\left(C_{2k}^{(2k\ell-i)}\right)(\lambda-\varrho_\ell)\\
&=Q_{k,\ell}(\lambda-\varrho_{\ell})-4k(\ell+1)\sum_{j=1}^n\lambda_{\ell}(H_j)^{2k-1}\varrho(H_j)\\
&=Q_{k,i}(\lambda).
    \end{align*}
    
    Together with the case $0\leq i<\ell$, this proves that $\psi_\ell(C_{2k}^{(2k\ell-i)})=Q_{k,i}$ for all $1\leq k\leq n$ and $0\leq i\leq\ell$.
    We next prove the algebraic independence of $Q_{k,i}$. 
    
    Since $\gamma_k=-2\sum_{j=1}^nH_j^{2k}$, the Newton identities imply that $\gamma_1,\dots ,\gamma_n$ are algebraically independent in $S(\mathfrak h)$, and thus also in $S(\mathfrak g_{\bar 0})$ under the natural inclusion. Apply Lemma \ref{indep} to $\gamma_1,\dots ,\gamma_n$, viewed as polynomial functions on $\mathfrak g_{\bar 0}^*$. Under the substitution of Lemma \ref{stru}, each $H_j$ is sent to \(\sum_{s=0}^{\ell}u^sH_j^{(\ell-s)}\). Consequently, the coefficient polynomial associated with \(\gamma_k\) at \(u^i\) is
    \[
    -2\left[u^i\right]\sum_{j=1}^{n}\left(\sum_{s=0}^{\ell}u^sH_j^{(\ell-s)}\right)^{2k}=Q_{k,i},
    \]
    where the equality follows from \eqref{eq:Qkidef}. Lemma \ref{indep} therefore gives the algebraic independence of the \(Q_{k,i}\) for \(1\leq k\leq n\) and \(0\leq i\leq\ell\).
    
    By Theorem \ref{main} and the definition of $\mathcal Q_{\ell}$, the map $\psi_{\ell}$ is an algebra isomorphism. The PBW projection and the shift by $\varrho_{\ell}$ both preserve the filtration, so $\psi_{\ell}$ is filtered. Its inverse is filtered as well. Indeed, each $Q_{k,i}$ is homogeneous of $2k$-degree, and $\psi_{\ell}^{-1}(Q_{k,i})=C_{2k}^{(2k\ell-i)}\in F_{2k}\U(\g_{\ell})$. Since the $Q_{k,i}$ are algebraically independent, every element of $\mathcal Q_{\ell}$ of degree at most $d$ is a linear combination of monomials in the $Q_{k,i}$ of total weighted degree at most $d$, with $Q_{k,i}$ assigned weight $2k$. Thus $\psi_{\ell}$ is an isomorphism of filtered algebras.
\end{proof}
\subsection{Harish-Chandra isomorphism}
Recall the Weyl group $W=\mathfrak{S}_n\ltimes (\mathbb Z_2)^n$ of $\mathfrak {sp}(2n)$. Let $W$ act diagonally on $\mathfrak h_\ell^*$. Thus $w(\lambda_0,\ldots,\lambda_\ell)=(w\lambda_0,\ldots,w\lambda_\ell)$.
\begin{theorem}\label{theo:fraciso}
    Let $\ell\ge 1$. Then $\mathcal Q_{\ell}$ is a proper subalgebra of $S(\mathfrak h_{\ell})^W$, and the two algebras have the same field of fractions. Consequently, the Harish-Chandra homomorphism $\psi_{\ell}$ extends uniquely to a field isomorphism
    $$
    \widetilde{\psi}_{\ell}:\operatorname{Frac}(\mathcal Z(\g_{\ell}))\longrightarrow \operatorname{Frac}\left(S(\mathfrak h_{\ell})^W\right)
    $$
\end{theorem}
\begin{proof}
    Since $\gamma_k$ is $W$-invariant, for any $w\in W$, we have
    $$
    \gamma_k((w\lambda)(u))=\gamma_k(w\lambda(u))=\gamma_k(\lambda(u)).
    $$
    Then comparing the coefficients of $u^i$, we have $Q_{k,i}(w\lambda)=Q_{k,i}(\lambda)$. Therefore, we have
    \begin{equation}\label{eq:SS1}
        \mathcal Q_{\ell}\subseteq S(\mathfrak h_{\ell})^W.
    \end{equation}

    To prove that the inclusion in \eqref{eq:SS1} is strict, take $\bar \lambda=(\varepsilon_1,0,\dots ,0)$, where $\varepsilon_1(H_j)=\delta_{1j}$. Then $\bar \lambda(u)=u^{\ell}\varepsilon_1$, and hence
    $$
    \gamma_k\left(\bar \lambda(u)\right)=-2u^{2k\ell}.
    $$
    Since $2k\ell>\ell$, we have $Q_{k,i}\left(\bar \lambda\right)=0$ for every $1\le k\le n$ and $0\le i\le \ell$. By \eqref{eq:Qkidef}, we also have $Q_{k,i}(0)=0$ for all such $k,i$. Since the $Q_{k,i}$ generate $\mathcal Q_\ell$, it follows that $f\left(\bar\lambda\right)=f(0)$ for every $f\in\mathcal Q_\ell$.
    Now consider the W-invariant polynomial $\sum\limits_{j=1}^n\left(H_j^{(0)}\right)^2$. Its values at $\bar \lambda$ and at the origin are  
    $$
        \sum_{j=1}^n\left(H_j^{(0)}\left(\bar \lambda\right)\right)^2=\sum_{j=1}^n\varepsilon_1(H_j)^2=1,\quad \sum_{j=1}^n\left(H_j^{(0)}(0)\right)^2=0.
    $$
    Thus, $\sum\limits_{j=1}^n\left(H_j^{(0)}\right)^2\notin \mathcal Q_{\ell}$, proving $\mathcal Q_{\ell}\subsetneq S(\mathfrak h_{\ell})^W$.

    It remains to prove the reverse inclusion of fields. By the definition of $Q_{k,i}$, we have
    $$
    Q_{k,i}=-4k\sum_{j=1}^{n}\left(H_j^{(\ell)}\right)^{2k-1}H_j^{(\ell-i)}+B_{k,i},
    $$
    where $1\le i\le \ell$ and $B_{k,i}\in \mathbb C\left[H_{j}^{(m)}|1\le j\le n,\ell-i<m\le \ell\right]$. Denote 
    $$
    \mathbf{h_i}=\left(H_1^{(\ell-i)},\dots ,H_n^{(\ell-i)}\right)^{\operatorname{t}},\quad \mathbf{Q_i}=(Q_{1,i},\dots ,Q_{n,i})^{\operatorname{t}},\quad \mathbf{B_i}=(B_{1,i},\dots ,B_{n,i})^{\operatorname{t}},
    $$
    and $A=\left(-4k\left(H_{j}^{(\ell)}\right)^{2k-1}\right)_{1\le k,j\le n}$.
    We have $\mathbf{Q_i}=A\mathbf{h_i}+\mathbf{B_i}$.
    Since 
    $$\det A=\left(\prod_{k=1}^{n}(-4k)\right)
 \left(\prod_{j=1}^{n}H_j^{(\ell)}\right)
 \prod_{1\le a<b\le n}\left(\left(H_b^{(\ell)}\right)^2-\left(H_a^{(\ell)}\right)^2\right)
\neq0,
    $$ 
    we have $\mathbf{h_i}=A^{-1}(\mathbf{Q_i}-\mathbf{B_i}).$ Therefore, 
$$
\mathcal F\left[\mathbf{h_1},\dots ,\mathbf{h_{\ell}}\right]=\mathcal F\left[\mathbf{Q_1},\dots ,\mathbf{Q_{\ell}}\right],\quad \mathcal F=\mathbb C\left(H_1^{(\ell)},\dots ,H_n^{(\ell)}\right).
$$

Now let $f\in S(\mathfrak h_{\ell})^W$. The preceding ring equality gives a unique finite expansion  
$$
f=\sum_{\alpha }f_{\alpha }Q^{\alpha },\quad f_{\alpha }\in F,\quad Q^{\alpha }=\prod_{i=1}^{\ell}\prod_{k=1}^nQ_{k,i}^{\alpha_{k,i}}.
$$
For $w\in W$, both $f$ and $Q_{k,i}$ are fixed by $w$. The uniqueness of the expansion therefore gives $w(f_{\alpha })=f_{\alpha}$ for every $\alpha $, so $f_{\alpha }\in F^W$.
Since $W$ is finite, we have 
\begin{align*}
    \mathcal F^W=&\operatorname{Frac}\left(\mathbb C\left[H_{1}^{(\ell)},\dots,H_{n}^{(\ell)}\right]^W\right)
    =\operatorname{Frac}(\mathbb C[Q_{1,0},\dots,Q_{n,0}])\\
    =&\mathbb C(Q_{1,0},\dots ,Q_{n,0}),
\end{align*}
where the second equality follows from \eqref{eq:Qk0} and the Newton identities. Thus every $f_{\alpha }$ lies in $\mathbb C(Q_{1,0},\dots ,Q_{n,0})\subseteq \operatorname{Frac}(\mathcal Q_{\ell})$. The expansion of $f$ now gives $
S(\mathfrak h_{\ell})^W\subseteq \operatorname{Frac(\mathcal Q_{\ell})}$. Taking fields of fractions and using \eqref{eq:SS1} for the opposite inclusion yields
$$
\operatorname{Frac}\left(S(\mathfrak h_{\ell})^W\right)= \operatorname{Frac}(\mathcal Q_{\ell}).
$$
Combined with Theorem \ref{theo:twHCeq}, this completes the proof.
\end{proof}
Finally, we use the Harish-Chandra homomorphism to characterize when two highest weights have the same central character.
\begin{proposition}
    Let $\ell\ge 1$ and $\lambda,\mu\in\mathfrak h_\ell^*$. Suppose that $\lambda_\ell$ is regular, which means that its stabilizer in $W$ is trivial. Since $W$ acts by signed permutations, this condition is equivalent to $\lambda_\ell(H_j)\neq 0$ for $1\leq j\leq n$ and $\lambda_\ell(H_p)\neq \pm\lambda_\ell(H_q)$ for $1\leq p<q\leq n$. Then $\chi_\lambda^\ell=\chi_\mu^\ell$ if and only if $\mu+\varrho_\ell=w(\lambda+\varrho_\ell)$ for some $w\in W$.
\end{proposition}
\begin{proof}
    By the definition of $\chi_{\lambda}^{\ell}$ and Theorem \ref{theo:twHCeq}, $\chi_\lambda^\ell=\chi_\mu^\ell$ if and only if 
    \begin{equation}\label{eq:judge}
        Q_{k,i}(\lambda+\varrho_\ell)=Q_{k,i}(\mu+\varrho_\ell),\quad  1\leq k\leq n,\quad  0\leq i\leq\ell.
    \end{equation}
    Since each $Q_{k,i}$ is $W$-invariant, \eqref{eq:judge} holds whenever $\mu+\varrho_\ell=w(\lambda+\varrho_\ell)$ for some $w\in W$.
    
     Conversely, suppose that $\chi_\lambda^\ell=\chi_\mu^\ell$. Since the $\ell$-th component of $\varrho_\ell$ is zero, setting $i=0$ in \eqref{eq:judge} and using \eqref{eq:Qk0} gives
    $$
\sum_{j=1}^{n}\lambda_\ell(H_j)^{2k}=\sum_{j=1}^{n}\mu_\ell(H_j)^{2k},\quad 1\leq k\leq n.
    $$
    By Newton’s identities, the elementary symmetric polynomials take the same values on the two tuples of squared coordinates. Hence, these tuples agree up to permutation. We may therefore choose a signed permutation $w\in W$ such that $w\lambda_\ell=\mu_\ell$. Fix $1\le i\le\ell$ and suppose that $(w(\lambda+\varrho_{\ell}))_r=(\mu+\varrho_{\ell})_r$ for $\ell-i<r\le \ell$. In the difference $Q_{k,i}(w(\lambda+\varrho_{\ell}))-Q_{k,i}(\mu+\varrho_{\ell})$, all terms involving only these higher components cancel, leaving
    \[
    \sum_{j=1}^{n}(-4k)\mu_\ell(H_j)^{2k-1}
    \bigl((w(\lambda+\varrho_{\ell}))_{\ell-i}(H_j)-(\mu+\varrho_{\ell})_{\ell-i}(H_j)\bigr)=0,
    \quad 1\leq k\leq n.
    \]
Since \(W\) preserves regularity, \(\mu_\ell=w\lambda_\ell\) is regular. This is equivalent to $\mu_{\ell}(H_j)\neq 0$ for $1\leq j\leq n$ and $\mu_{\ell}(H_p)\neq\pm\mu_{\ell}(H_q)$ for $1\leq p<q\leq n$. Therefore, the determinant formula given in Theorem \ref{theo:fraciso} shows that the coefficient matrix is invertible. It follows that \((w(\lambda+\varrho_{\ell}))_{\ell-i}=(\mu+\varrho_{\ell})_{\ell-i}\). Induction on \(i\) now gives $w(\lambda+\varrho_{\ell})=\mu+\varrho_{\ell}$, as required.
\end{proof}
\begin{remark}
The regularity hypothesis is necessary. Let \(\bar\lambda=(\varepsilon_1,0,\ldots,0)\in\mathfrak h_\ell^*\). As shown in the proof of Theorem \ref{theo:fraciso}, \(Q_{k,i}(\bar\lambda)=Q_{k,i}(0)=0\) for all \(1\leq k\leq n\) and \(0\leq i\leq\ell\). The central character formula, therefore, gives
\[
\chi_{\bar\lambda-\varrho_\ell}^{\ell}
=\chi_{-\varrho_\ell}^{\ell}.
\]
The corresponding shifted weights are \(\bar\lambda\) and \(0\), which are in distinct \(W\)-orbits because \(W\cdot 0=0\) and \(\bar\lambda\neq 0\).
\end{remark}

\section{An application to the Feigin--Frenkel center}\label{sec:ffosp}
We apply Theorem~\ref{theo:Yglge}{} to prove the case $M=1$ of
Molev and Nurcombe's conjecture \cite[Conjecture 2.3]{molev2026Segal}.
Our argument follows the filtered approach for simple Lie algebras
in \cite[Theorem 6.3.3]{molev2018Sugawara}. The Key point is to compare
the principal symbols of their vectors with our Takiff invariants.

In the rest of the paper, we write $x[r]=x\otimes z^r$. The purpose of this is to allow for comparison with the notation in Molev's articles.
Reserving $t$ for the Takiff variable. Set
$\g_-=z^{-1}\g[z^{-1}]$. We use the critical cocycle
\[
 [x[r],y[s]]=[x,y][r+s]+r\delta_{r,-s}\kappa_{\rm crit}(x,y)K,
\]
where $\kappa_{\rm crit}(x,y)=-\tfrac12\operatorname{str}_{\g}
 (\operatorname{ad}x\,\operatorname{ad}y)$ with $K$ acting as $1$. Equivalently, the level is $2n+1$ for
the form $\tfrac12\operatorname{str}(xy)$.
By PBW theorem, we identify the universal critical vacuum module with
$\U(\g_-)$. Under this identification, its vertex algebra center is
\[
 \mathfrak z(\widehat\g)=
 \{v\in \U(\g_-)\mid x[r]v=0\ \text{for all }x\in\g,\ r\ge0\},
\]
where the action is on the vacuum module. The center is a
supercommutative subalgebra of $\U(\g_-)$ stable under the translation
derivation $\tau x[-a]=a x[-a-1]$ for $a\ge1$.
Let $\Phi_m$ be the vectors of \cite[(2.7)]{molev2026Segal} specialized to $M=1$.

We first describe the classical invariants. Give $\U(\g_-)$ its
PBW filtration by length. On $S(\g_-)$ the induced action of $\g[z]$
is by superderivations determined by
\[
 x[r]\cdot y[-a]=
 \begin{cases}[x,y][r-a],&r<a,\\0,&r\ge a,\end{cases}
 \qquad r\ge0,\quad a\ge1 .
\]
Indeed, a central contraction lowers the length, as does moving a
nonnegative mode through the remaining factors until it produces
a negative mode or annihilates the vacuum. Thus
\begin{equation}\label{ff:incl}
 \operatorname{gr}\mathfrak z(\widehat\g)
 \subseteq S(\g_-)^{\g[z]} .
\end{equation}
For $f\in S(\g)$ let $f[-1]$ denote the image under $x\mapsto x[-1]$,
and set $p_k=\sigma_{2k}(C_{2k})\in S(\g)^\g$ as above.
We also write $\tau$ for the induced derivation of $S(\g_-)$.

By Theorem~\ref{theo:Yglge}, we immediately have the following theorem, which is a generalization of the Beilinson-Drinfeld-Ra\"{i}s-Tauvel Theorem for $\mathfrak{osp}(1|2n)$.
\begin{theorem}[Beilinson-Drinfeld-Ra\"{i}s-Tauvel Theorem]\label{ff:jets}
The algebra $S(\g_-)^{\g[z]}$ is freely generated by
$\tau^i(p_k[-1])$ for $1\le k\le n$ and $i\ge0$.
\end{theorem}
\begin{proof}
For $\ell\ge1$ denote $W_\ell=\bigoplus_{a=1}^{\ell+1}\g[-a]$.
The action on $W_\ell$ factors through $\g_\ell$ via $z\mapsto t$.
The linear isomorphism
\[
 \theta_\ell:\g_\ell\longrightarrow W_\ell,\qquad
 x^{(s)}=x\otimes t^s\mapsto x[s-\ell-1]
\]
intertwines the adjoint action with the above action. Indeed,
$x[r]$ acting on $y[s-\ell-1]$ gives $[x,y][r+s-\ell-1]$
if $r+s\le\ell$ and zero otherwise. Extending to symmetric
superalgebras gives
$\theta_\ell(S(\g_\ell)^{\g_\ell})=S(W_\ell)^{\g[z]}$.

Recall that $P_{k,i}$ is the coefficient of $u^i$ obtained by
substituting $x\mapsto\sum\limits_{j=0}^\ell x^{(\ell-j)}u^j$ in $p_k$.
Since
\[
 \theta_\ell\left(\sum_{j=0}^\ell x^{(\ell-j)}u^j\right)
 =\sum_{j=0}^\ell x[-j-1]u^j
 \equiv e^{u\tau}x[-1]\pmod {u^{\ell+1}},
\]
multiplicativity of $e^{u\tau}$ gives
\begin{equation}\label{ff:jet}
 \theta_\ell(P_{k,i})=\frac{1}{i!}\tau^i(p_k[-1]),
 \qquad 0\le i\le\ell .
\end{equation}
By Theorem~\ref{theo:Yglge} these elements freely generate the invariants
in $S(W_\ell)$. Hence, we have
$$
\begin{aligned}
S(\mathfrak g_-)^{\mathfrak g[z]}
&=\bigcup_{\ell\geq1}S(W_\ell)^{\mathfrak g[z]}\\
&=\bigcup_{\ell\geq1}
\mathbb C\!\left[\tau^i(p_k[-1])\mid 1\leq k\leq n,\ 0\leq i\leq\ell\right]\\
&=\mathbb C\!\left[\tau^i(p_k[-1])\mid 1\leq k\leq n,\ i\geq0\right].
\end{aligned}
$$
\end{proof}
And $\tau^i(p_k[-1])$, for $1\le k\le n$ and $i\ge0$, are algebraically independently.

\begin{lemma}\label{ff:symbol}
For $1\le k\le n$ the $2k$-degree component of $\Phi_{2k}$ is
$q_k[-1]$, where $q_k\in S(\g)^\g$ satisfies
\begin{equation}\label{ff:newton}
 q_0=1,\qquad 2kq_k=\sum_{j=1}^k p_j q_{k-j}.
\end{equation}
In particular $q_k=p_k/(2k)+R_k(p_1,\ldots,p_{k-1})$
for a polynomial $R_k$.
\end{lemma}
\begin{proof}
In \cite[(2.7)]{molev2026Segal} a summand indexed by a partition $\lambda$
has PBW degree at most its length. Only $\lambda=(1^{2k})$
can contribute in $2k$-degree, and its scalar coefficient is
$Y_{2k,2k}(-2n)c_{(1^{2k})}=1$. Hence, the $2k$-degree component
is $q_k[-1]$ with
\[
 q_k=\operatorname{str}_{1,\ldots,2k}
 H^{(2k)}\mathcal F_1\cdots\mathcal F_{2k},\quad
 \mathcal F=\sum_{i,j}(-1)^{|i||j|+|i|+|j|}
 e_{ij}\otimes F_{ij}\in\operatorname{End}V\otimes S(\g).
\]
Here $H^{(m)}$ is the normalized symmetrizer for the signed
permutation action on $V^{\otimes m}$. By \cite[Theorem 2.1]{molev2026Segal}, $\Phi_{2k}$ is central, so $x[0]\Phi_{2k}=0$ for every $x\in \g$. Since \([x[0],y[-a]]=[x,y][-a]\) for \(a\geq1\), $x[0]$ preserves the PBW filtration and makes the embedding \(S(\mathfrak g)\hookrightarrow S(\mathfrak g_-)\), \(f\mapsto f[-1]\), \(\mathfrak g\)-equivariant. Taking the $2k-$degree component therefore gives
\[
0=\sigma_{2k}\left(x[0]\Phi_{2k}\right)
=x[0]\cdot q_k[-1]
=(x\cdot q_k)[-1].
\]
By injectivity, $x\cdot q_k=0$ for every $x\in \g$, and hence $q_k\in S(\g)^\g$.

Under Cartan restriction, we have
$\mathcal F$ becomes
\[ \operatorname{Res}_{\mathfrak h}\mathcal F=D=\operatorname{diag}(-H_1,\ldots,-H_n,0,H_n,\ldots,H_1).\]
$H^{(m)}$ projects onto $S^m(V)$ and commutes with $D^{\otimes m}$. And $D|_{V_{\bar 0}}=0$. Denote $D_1=D|_{V_{\bar 1}}$, we obtain
\begin{align*}
    &\sum_{m\ge0}u^m\operatorname{str}_{V^{\otimes m}}(H^{(m)}D^{\otimes m})=\operatorname{str}_{S^m(V)}(D^{\otimes m}|_{S^m(V)})\\
    =&\sum_{m\ge 0}(-u)^m\operatorname{tr}(\Lambda^mD_1)=\operatorname{det}(I-uD_1)=\prod_{a=1}^n(1-u^2H_a^2).
\end{align*}
Comparing the coefficients of $u^{2k}$, we obtain $\operatorname{Res}_{\mathfrak h}q_k=(-1)^k\mathfrak e_k(H_1^2,\ldots,H_n^2)\ne0$, where $\mathfrak e_k$ denotes the $k$-th elementary symmetric polynomial. Thus $\Phi_{2k}$ has PBW degree $2k$.
Since $\operatorname{Res}_{\mathfrak h}p_j=-2\sum_a H_a^{2j}$, by Newton's identities and the injectivity of the Cartan restriction on $S(\g)^\g$, \eqref{ff:newton} is proved.
\end{proof}

\begin{theorem}[Feigin-Frenkel Theorem]\label{thm:FFosp}
The vectors $\Phi_2,\Phi_4,\ldots,\Phi_{2n}$ form a complete set
of Segal-Sugawara vectors for $\g$. More precisely,
\[
 \mathfrak z(\widehat\g)=
 \mathbb C\left[\tau^i\Phi_{2k}\mid 1\le k\le n,\ i\ge0\right],
\]
and are all algebraically independent generators.
\end{theorem}
\begin{proof}
By \eqref{ff:newton}, the change from the $p_k$ to the $q_k$
is triangular with invertible diagonal. Applying $\tau^i$ gives
the same diagonal $1/(2k)$, with all remaining terms involving
only derivatives of $p_j[-1]$ with $j<k$ and orders at most $i$.
This change is invertible at every finite order. Theorem~\ref{ff:jets}
therefore gives a free generating family $\tau^i(q_k[-1])$
of $S(\g_-)^{\g[z]}$.

Translation preserves the filtration. Therefore, $\sigma_{2k}(\tau^i\Phi_{2k})=\tau^i(q_k[-1])$.
Let $A$ be the subalgebra generated by the elements $\tau^i\Phi_{2k}$, equipped
with the induced filtration. By centrality and \eqref{ff:incl}, we have
\[
 S(\g_-)^{\g[z]}\subseteq\operatorname{gr}A
 \subseteq\operatorname{gr}\mathfrak z(\widehat\g)
 \subseteq S(\g_-)^{\g[z]} .
\]
For any central vector of degree $d$, subtract an element of $A$
with the same $d$-degree component. The difference is central with degree
at most $d-1$, so induction starting with the scalars gives
$\mathfrak z(\widehat\g)=A$. 

Assign weight $2k$ to each variable $T_{k,i}$. Suppose that a nonzero polynomial $ f_T\in \mathbb C[T_{k,i}]$ satisfies $f_T(\tau ^i\Phi_{2k})=0$. Let $d$ be the weighted degree of $f_T$ and $(f_T)_d$ its homogeneous component of weight $d$. Then, we have 
$$
0=\sigma_d(f_T(\tau^i\Phi_{2k}))=(f_T)_d\left(\sigma_{2k}\left(\tau^i\Phi_{2k}\right)\right)=(f_T)_d(\tau^i(q_k[-1])).
$$
Since $(f_T)_d\ne 0$, this contradicts the algebraic independence of the elements $\tau^i(q_k[-1])$. Hence, the elements $\tau^i\Phi_{2k}$ are algebraic independence. 

Consequently, \[
 \mathfrak z(\widehat\g)=
 \mathbb C\left[\tau^i\Phi_{2k}\mid 1\le k\le n,\ i\ge0\right],
\]
and are all algebraically independent generators.
\end{proof}

\textbf{Declaration on the Use of Generative AI:} The authors used OpenAI’s ChatGPT
to improve the language and presentation of the manuscript and as an additional tool to verify the logical consistency of some proofs. All mathematical arguments, statements, and references were independently verified by the authors, who take full responsibility for the content of the paper.
\bigskip

\textbf{Data Availability Statement:} Not applicable
\bigskip

\textbf{Conflicts of Interest:} The authors have no conflicts of interest to declare that are relevant to this article.
\input{references.tex}
\end{document}